\documentclass[11pt]{amsart}
\usepackage{amsmath,amssymb,amsthm,times}
\usepackage{mathtools,mathrsfs}
\usepackage{microtype}
\usepackage[colorlinks=true]{hyperref}

\numberwithin{equation}{section}
\theoremstyle{plain}
\newtheorem{theorem}{Theorem}[section]
\newtheorem{lemma}[theorem]{Lemma}
\newtheorem{proposition}[theorem]{Proposition}

\theoremstyle{definition}

\theoremstyle{remark}

\allowdisplaybreaks[4]
\hypersetup{pdftitle={On the number of blow-up points of extremal solutions in convex domains},%
 pdfauthor={Kelei Wang, Juncheng Wei, Ke Wu and Wen Yang}}
\begin{document}

\title[Blow-up points of extremal solutions in convex domains]{On the number of blow-up points of extremal solutions in convex domains}

\author[K. Wang]{Kelei Wang}
\address{Kelei Wang, School of Mathematics and Statistics, Wuhan University, Wuhan 430072, China}

\author[J.C. Wei]{Juncheng Wei}
\address{Juncheng Wei, Department of Mathematics, The Chinese University of Hong Kong, Hong Kong, China}

\author[K. Wu]{Ke Wu}
\address{Ke Wu, Department of Mathematics, Yunnan Normal University, Kunming 650500, China}

\author[W. Yang]{Wen Yang}
\address{Wen Yang, Department of Mathematics, University of Macau, Macao, China}

\begin{abstract}
Let $u^*$ be the extremal solution of the Dirichlet problem
$-\Delta u = \lambda F(u)$ in a bounded convex domain of $\mathbb{R}^{n}$.
Brezis asked whether $u^*$, if unbounded, blows up at just one point.
We prove that, for $n \geq 10$, the number of blow-up points can be
any integer $k \geq 2$. In our examples the points are collinear,
the domain is smooth and uniformly convex, and $F$ is smooth with
$F,F',F'' > 0$. Moreover, $F(t) = e^{t}$ for all large $t$.
\end{abstract}


\maketitle

\section{Introduction}
Let $\Omega \subset \mathbb{R}^{n}$ be a smooth bounded domain. Consider
\begin{equation}\label{problem}
 \begin{cases}
 -\Delta u = \lambda F(u),\quad u > 0 &\text{in }\Omega,\\
 u = 0 &\text{on }\partial\Omega,
 \end{cases}
\end{equation}
where
\begin{equation*}
 F \in C^{\infty}([0,\infty)),\quad F > 0,\quad F',F''\geq 0,\qquad
 \lim_{t \to \infty}F(t)/t = \infty .
\end{equation*}
Write $u_{\lambda}$ for the minimal solution. Put
\begin{equation*}
 \lambda^* = \sup\{\lambda > 0:\eqref{problem}\text{ admits a classical solution}\},
 \qquad u^* = \lim_{\lambda \uparrow \lambda^*}u_{\lambda} .
\end{equation*}
For $0 < \lambda < \lambda^*$ the minimal solution exists and is stable
\cite{CR,BV,Dup}. See also \cite[Theorem~1.7]{CFRS}.
For any solution $u$ set
\begin{equation*}
 \Sigma(u) = \{q \in \Omega:
 \|u\|_{L^{\infty}(B_{r}(q))} = \infty \text{ for every }B_{r}(q)\Subset\Omega\}.
\end{equation*}
Brezis \cite[Open Problem 6.2, p.~327]{B} asked whether $\Sigma(u^*)$ consists
of a single point if $u^*$ is unbounded and $\Omega$ is convex.
See also \cite[Problem 5, p.~464]{BV}.

\begin{theorem}\label{main}
Let $n \geq 10$ and $k \geq 2$. There are a bounded $C^{\infty}$ uniformly convex
domain $\Omega \subset \mathbb{R}^{n}$ and a smooth function $F$ such that
\begin{equation*}
 \begin{gathered}
 F,F',F'' > 0\quad \text{on }[0,\infty),\qquad F(t) = e^{t}
       \quad \text{for all sufficiently large }t,\\
 \lambda^* = 1,\qquad u^* \in H^{1}_{0}(\Omega),\qquad
 \Sigma(u^*) = \{q_{1},\ldots,q_{k}\},\qquad q_{i} \ne q_{j}\quad (i \ne j).
 \end{gathered}
\end{equation*}
The points $q_{i}$ lie on a line. For some $\beta > 0$, as $x \to q_{i}$,
\begin{equation}\label{asym}
 u^*(x) = -2\log|x-q_{i}|+\log(2(n-2))+O(|x-q_{i}|^{\beta}).
\end{equation}
As $\lambda \uparrow 1$, $u_{\lambda}(q_{i}) \to \infty$ and
$u_{\lambda} \to u^*$ in $C^{\infty}_{\mathrm{loc}}(\overline{\Omega} \setminus \Sigma(u^*))$.
Moreover, for some $\mu > 0$,
\begin{equation}\label{stability}
 \int_{\Omega} \big(|\nabla \xi|^{2}-F'(u^*)\xi^{2}\big)\,{\rm d}x
 \geq \mu \int_{\Omega}\xi^{2}\,{\rm d}x\qquad (\xi \in H^{1}_{0}(\Omega)).
\end{equation}
For $n > 10$ the right hand side can be replaced by
$\mu \int_{\Omega}|\nabla \xi|^{2}\,{\rm d}x$, possibly decreasing $\mu$.
\end{theorem}

The lower bound on $n$ is sharp. Indeed, $u^*$ is bounded for $n \leq 9$
by Cabr\'e, Figalli, Ros-Oton and Serra \cite[Corollary~1.8]{CFRS}.
In a ball, $u_{\lambda}$ is radial and decreasing. For instance,
if $n \geq 10$ and $\Omega = B_{1}$, then
\begin{equation*}
 F(t) = e^{t}\quad \Longrightarrow \quad
 \lambda^* = 2(n-2),\qquad u^*(x) = -2\log|x|
\end{equation*}
by Joseph and Lundgren \cite{JL}. See also \cite[Section~5]{BV}.
For one singular point in a given smooth bounded convex domain, see
Peng, Tao and Zou \cite{PTZ}, whose perturbation and Hessian formula
we adapt in Section~\ref{prepare}.

In our example $F$ differs from $e^{t}$ at finite values of $t$.
The question for $F(t) = e^{t}$ on $[0,\infty)$ remains open.

The regular part of the construction is of independent interest.

\begin{theorem}\label{regular}
Given $n \geq 8$ and $k \geq 2$, there exist $a,b,c > 0$ and a bounded
smooth uniformly convex domain $\Omega \subset \mathbb{R}^{n}$ such that
\begin{equation*}
 \begin{cases}
 -\Delta h = ah+b+ch^{2},\quad h > 0 &\text{in }\Omega,\\
 h = 0 &\text{on }\partial\Omega
 \end{cases}
\end{equation*}
has a strictly stable solution, i.e.,
\begin{equation*}
 \lambda_{1}(-\Delta - a-2ch) > 0 .
\end{equation*}
This solution has precisely $k$ absolute maxima. They are
nondegenerate and lie on a straight line.
\end{theorem}

In dimension two, see Cabr\'e and Chanillo \cite[Theorem~1]{Chan}
for uniqueness of the critical point.
In our construction $n = d+2$. We prescribe the maximum on a $d$-ball
as a function of the next variable. A potential in this equation
determines the width in the last variable. The dimensional
restrictions in the two theorems come from
\begin{equation*}
 \begin{aligned}
 c\rho^{4}-C\rho^{d-1}& > 0 &&\text{for }d \geq 6,\quad 0 < \rho\ll 1
                 &&\text{(convexity)},\\
 2(n-2)&\leq \frac{(n-2)^{2}}{4} &&\text{for }n \geq 10
                 &&\text{(stability)}.
 \end{aligned}
\end{equation*}
The difficulty is to use one and the same $F$ at the $k$ maxima.
Once the Hessians are nearly scalar, it suffices to adjust a common
level and $k-1$ differences of heights, cf.\ \eqref{volume}.

We use the maximum principle for operators with positive first
Dirichlet eigenvalue \cite{BNV} and the elliptic estimates in
\cite[Chapters~3, 4, 6, 8 and 9]{GT}.

\section{The value at the center of a ball}\label{ball}

Let $B$ be the unit ball of $\mathbb{R}^{d}$, $d \geq 6$.
Let $m$ be the convolution of $t\mapsto\max\{t,0\}$ with an even
mollifier supported in $(-1/4,1/4)$. Thus
\begin{equation*}
 m''\geq 0,\qquad 0 \leq m'\leq 1,\qquad
 m(t) = \begin{cases}
 0 &\text{if }t \leq -1/4,\\
 t &\text{if }t \geq 1/4.
 \end{cases}
\end{equation*}
For $0 < \rho < 1/4$ define
\begin{equation}\label{pot}
 P(x,s) = |x|+\rho\,m\left(\frac{\rho+s-|x|}{\rho}\right),
 \qquad |s| < \rho/4.
\end{equation}
This is a smooth convex function of $(x,s)$. Indeed it is convex in
$(|x|,s)$, nondecreasing in $|x|$, and equal to $\rho+s$ near $x = 0$.
At $s = 0$ we have
\begin{equation}\label{cut}
 \mathbf{1}_{B_{3\rho/4}} \leq P_{s} \leq \mathbf{1}_{B_{5\rho/4}},\qquad
 0 \leq P_{ss} \leq C\rho^{-1}\mathbf{1}_{B_{5\rho/4}}.
\end{equation}

For fixed $b,\gamma,\nu > 0$ we determine $q$ by prescribing
the value at zero,
\begin{equation}\label{center}
 \begin{cases}
 (-\Delta+P(x,s)+q-\nu)V = b+\gamma V^{2} &\text{in } B,\\
 V = 0 &\text{on }\partial B,\\
 V(0) = H .
 \end{cases}
\end{equation}

\begin{lemma}\label{curve}
For some $\rho,b,\gamma,\nu > 0$, \eqref{center} has a smooth branch
$(V,q)(s,H)$ near $(0,1)$. On this branch $V > 0$ and
\begin{equation*}
 q(0,1) = q_{H}(0,1) = 0,\qquad q_{ss}(0,1) > 0.
\end{equation*}
Take $H_{*} < 1$ close enough to $1$. Near $(0,H_{*})$ we have
\begin{equation}\label{stableball}
 q_{ss} > 0,\qquad
 \lambda_{1}(-\Delta+P+q-\nu-2\gamma V) > 0.
\end{equation}
There $V$ attains its maximum only at zero.
\end{lemma}

\begin{proof}
Let $P_{0} = P(\cdot,0)$. We first choose $\nu$ and $b$ so that
\begin{equation}\label{base}
 \left\{\begin{array}{ll}
 -\Delta v+(P_{0}-\nu)v = b+\gamma v^{2}, &v(0) = 1,\\
 L\phi := -\Delta\phi+(P_{0}-\nu-2\gamma v)\phi = 0,
       &\displaystyle\int_{B}\phi^{2}\,{\rm d}x = 1,\\
 v = \phi = 0 &\text{on }\partial B .
 \end{array}\right.
\end{equation}
Let $(\Lambda,e)$ denote the first Dirichlet eigenpair of
$-\Delta+|x|$ in $B$, $e > 0$, $\|e\|_{L^{2}(B)} = 1$. If $\gamma = 0$ and
$P_{0} = |x|$, \eqref{base} is solved by
\begin{equation*}
 (v,\phi,\nu,b) = \left(\frac{e}{e(0)},e,\Lambda,0\right).
\end{equation*}
At this solution put $A=-\Delta+|x|-\Lambda$. Since $\ker A=\mathbb{R}e$,
the Fredholm alternative gives
\begin{align*}
 A\dot{v}-\dot{b}-\dot{\nu}\frac{e}{e(0)}=f,\qquad
 & A\dot{\phi}-\dot{\nu}e=g,\\
 \dot{b}\int_{B} e\,{\rm d}x=-\int_{B} fe\,{\rm d}x-\frac{\dot{\nu}}{e(0)},\qquad
 &\dot{\nu}=-\int_{B} ge\,{\rm d}x .
\end{align*}
The remaining two data are $\dot{v}(0)$ and $2\int_{B} e\dot{\phi}\,{\rm d}x$.
They fix the two multiples of $e$. Thus, for $p>d$, the linearization
is an isomorphism from $(W^{2,p}(B)\cap W^{1,p}_{0}(B))^{2}\times\mathbb{R}^{2}$
onto $L^{p}(B)^{2}\times\mathbb{R}^{2}$.
The implicit function theorem applies with $P_{0}\in C(\overline B)$
as a parameter. In fact, $\|P_{0}-|x|\|_{\infty}\leq C\rho$ and
\begin{equation*}
 \lim_{\rho,\gamma\to0^{+}}
 \left(\left\|v-\frac{e}{e(0)}\right\|_{C^{1}(\overline B)}
       +\|\phi-e\|_{C^{1}(\overline B)}\right)=0 .
\end{equation*}
By Hopf's lemma $v,\phi>0$ for small $\rho,\gamma>0$.
Testing \eqref{base} against $\phi$ gives
\begin{equation}\label{b}
 0=\int_{B}\phi Lv\,{\rm d}x
 = b\int_{B}\phi\,{\rm d}x-\gamma\int_{B} v^{2}\phi\,{\rm d}x,
 \qquad\lambda_{1}(L)=0 .
\end{equation}
Thus $b>0$. We fix $\gamma$ and let $\rho$ be small.
The derivative in \eqref{center} is invertible at $(V,q)=(v,0)$.
Indeed,
\begin{equation*}
 L\psi+tv=f,\qquad
 t=\frac{\displaystyle\int_{B} f\phi\,{\rm d}x}
         {\displaystyle\int_{B} v\phi\,{\rm d}x},
\end{equation*}
and $\psi(0)$ determines the multiple of $\phi$ since $\phi(0)>0$.
This gives the branch by the implicit function theorem.
By local uniqueness, $v,\phi,V$ are radial.

Differentiate at $(s,H) = (0,1)$. With $w = V_{s}$, $S = P_{s}+q_{s}$ we have
\begin{equation*}
 \left\{\begin{array}{ll}
 LV_{H} = -q_{H}v,&V_{H}(0) = 1,\\
 Lw = -Sv,&w(0) = 0,\\
 LV_{ss} = 2\gamma w^{2}-2Sw-(P_{ss}+q_{ss})v,&V_{ss}(0) = 0.
 \end{array}\right.
\end{equation*}
Multiplying by $\phi$ and integrating over $B$ gives
\begin{equation}\label{first}
 q_{H} = 0,\qquad V_{H} = \frac{\phi}{\phi(0)},\qquad
 q_{s} = -\frac{\displaystyle\int_{B} P_{s} v\phi\,{\rm d}x}
            {\displaystyle\int_{B} v\phi\,{\rm d}x},
 \qquad -C\rho^{d} \leq q_{s} < 0
\end{equation}
and
\begin{equation}\label{second}
 q_{ss}\int_{B} v\phi\,{\rm d}x
 = 2\gamma\int_{B} w^{2}\phi\,{\rm d}x
   -2\int_{B} Sw\phi\,{\rm d}x-\int_{B} P_{ss}v\phi\,{\rm d}x .
\end{equation}

\smallskip
\noindent\textit{The sign of $q_{ss}$.}\enspace
Since $L\phi = 0$ and $Lw = -Sv$, we have
\begin{equation*}
 r^{d-1}\phi(r)^{2}\left(\frac{w}{\phi}\right)'(r)
 = \int_{0}^{r} t^{d-1}S(t)v(t)\phi(t)\,{\rm d}t,\qquad 0 < r < 1 .
\end{equation*}
Here $S$ is nonincreasing, and the integral is zero at $r = 1$ by
\eqref{first}. Thus $w/\phi$ is nondecreasing. It starts at zero.
For $r \leq 5\rho/4$ both $v$ and $\phi$ are bounded above and away
from zero, uniformly in $\rho$. By \eqref{cut},
\begin{equation*}
 0 \leq (w/\phi)'(r) \leq Cr\quad (r \leq 5\rho/4),\qquad
 (w/\phi)'(r) \geq cr\quad (r \leq 3\rho/4).
\end{equation*}
It follows that
\begin{equation*}
 0 \leq w \leq C\rho^{2}\quad \text{on }\operatorname{supp}P_{s},\qquad
 w \geq c\rho^{2}\phi \quad (3\rho/4 \leq r < 1).
\end{equation*}
Consequently
\begin{equation*}
 \int_{B} w^{2}\phi\,{\rm d}x \geq c\rho^{4},\qquad
 \int_{B} Sw\phi\,{\rm d}x \leq \int_{B} P_{s} w\phi\,{\rm d}x
 \leq C\rho^{d+2}.
\end{equation*}
By \eqref{cut} and \eqref{second},
\begin{equation}\label{gain}
 q_{ss} \geq c\gamma \rho^{4}-C(\rho^{d+2}+\rho^{d-1}) > 0
\end{equation}
for small $\rho$, since $d \geq 6$.

\smallskip
\noindent\textit{Strict stability.}\enspace
Let $\lambda_{1}(s,H)$ denote the eigenvalue in \eqref{stableball}.
By \eqref{first},
\begin{equation*}
 \partial_{H}\lambda_{1}(0,1)
 = \int_{B}(q_{H}-2\gamma V_{H})\phi^{2}
 = -\frac{2\gamma}{\phi(0)}\int_{B} \phi^{3} < 0 .
\end{equation*}
This proves \eqref{stableball} by continuity. For $x_{1} > 0$ in $B$,
\begin{equation*}
 (-\Delta+P+q-\nu-2\gamma V)V_{x_{1}} = -P_{x_{1}}V \leq 0 .
\end{equation*}
By radial symmetry and Hopf's lemma, $V_{x_{1}} = 0$ on the flat
boundary and $V_{x_{1}} < 0$ on the open hemisphere. Now
\eqref{stableball} and the maximum principle give $V_{x_{1}} < 0$ in
the half-ball.
\end{proof}

\section{Two elliptic estimates}\label{estimates}

\subsection{A long cylinder}

Suppose that $P = P(x,s)$ and $V = V(x,s)$ are smooth,
$P \geq 0$ and, for $-\sigma \leq s \leq \sigma$,
\begin{equation*}
 \left\{\begin{array}{ll}
 -\Delta_{x} V+(P-\nu)V = b+\gamma V^{2},\quad V > 0 &\text{in } B,\\
 V = 0 &\text{on } \partial B.
 \end{array}\right.
\end{equation*}
We assume that
\begin{equation*}
 L_{s} = -\Delta_{x}+P-\nu-2\gamma V,\qquad
 \inf_{|s| \leq \sigma}\lambda_{1}(L_{s}) \geq 2\eta > 0.
\end{equation*}
The estimates below are uniform on compact families of such data.

\begin{lemma}\label{long}
For $\tau > 0$ small the problem
\begin{equation*}
 \left\{\begin{array}{ll}
 -\Delta_{x} A-\tau^{2} A_{ss}+(P-\nu)A = b+\gamma A^{2}
         &\text{in } B \times (-\sigma,\sigma),\\
 A = 0 &\text{on } \partial(B \times (-\sigma,\sigma))
 \end{array}\right.
\end{equation*}
has a solution $A > 0$ with first linearized eigenvalue $\geq \eta$.
Moreover, for some $c,C > 0$ independent of $\tau$,
\begin{equation}\label{longest}
 -C\left(\tau^{2}+e^{-c(\sigma-|s|)/\tau}\right)
 \leq A-V \leq C\tau^{2}.
\end{equation}
\end{lemma}
\begin{proof}
Let $\Phi = \Phi(x,s)$ be given by $L_{s}\Phi = 1$ in $B$, $\Phi = 0$ on
$\partial B$. Then $\Phi > 0$ in $B$ and
\begin{equation*}
 \sup_{|s| \leq \sigma}
 \left(\|\Phi\|_{\infty}+\|\Phi_{s}\|_{\infty}+\|\Phi_{ss}\|_{\infty} \right) < \infty .
\end{equation*}
We take $K > 1+\|V_{ss}\|_{\infty}$. For $\tau$ small,
\begin{align*}
 &\left(-\Delta_{x}-\tau^{2}\partial_{s}^{2}+P-\nu \right)(V+K\tau^{2}\Phi)
      -b-\gamma(V+K\tau^{2}\Phi)^{2}\\
 &\hspace{15mm} = \tau^{2}(K-V_{ss})
            -\tau^{4}(K\Phi_{ss}+\gamma K^{2}\Phi^{2}) \geq 0 .
\end{align*}
Monotone iteration from zero yields $0 < A \leq V+K\tau^{2}\Phi$.
Integrating in $s$ the bound on the first eigenvalue in $B$, we get
\begin{equation*}
 \lambda_{1}\left(-\Delta_{x}-\tau^{2}\partial_{s}^{2}+P-\nu-2\gamma A\right)
 \geq 2\eta-2\gamma K\tau^{2}\|\Phi\|_{\infty} \geq \eta .
\end{equation*}

For the reverse inequality take
\begin{equation*}
 \mathcal{L} = L_{s}-\tau^{2}\partial_{s}^{2},\qquad
 J = 1+C_{0}\Phi,\qquad
 L_{s}J = P-\nu-2\gamma V+C_{0} \geq 1 .
\end{equation*}
For $c > 0$ small and $\tau$ sufficiently small we have
\begin{align*}
 \mathcal{L}(V-A)&= -\gamma(V-A)^{2}-\tau^{2}V_{ss} \leq C\tau^{2},\\
 \mathcal{L} J&= L_{s}J-\tau^{2}J_{ss} \geq \frac{1}{2},\\
 \exp\left(\tfrac{c(\sigma \pm s)}{\tau}\right)
 \mathcal{L}\left(J\exp\left(-\tfrac{c(\sigma \pm s)}{\tau}\right)\right)
 &= L_{s}J-c^{2}J \pm 2c\tau J_{s}-\tau^{2}J_{ss} \geq \frac{1}{2} .
\end{align*}
Since $J \geq 1$ and $A = 0$ at $s = \pm \sigma$, comparison gives
\begin{equation*}
 V-A \leq CJ\left(\tau^{2}+\exp\left(-\frac{c(\sigma+s)}{\tau}\right)
                  +\exp\left(-\frac{c(\sigma-s)}{\tau}\right)\right).
\end{equation*}
\end{proof}

\subsection{A thin domain}

Let $D$ be a bounded convex domain in $\mathbb{R}^{n-1}$.
For $P \in C^{\infty}(\overline{D})$, $P \geq 0$ convex, put
\begin{equation*}
 a_{h}(X) = 1-\frac{h^{2}}{2}P(X),\qquad
 \Omega_{h} = \left\{(X,z):X \in D,\quad |z| < \frac{\pi h}{2}a_{h}(X)\right\}.
\end{equation*}
For small $h > 0$, $a_{h}$ is positive and concave. Hence $\Omega_{h}$
is convex. The first eigenvalue on the interval in $z$ is
\begin{equation*}
 \frac{1}{h^{2} a_{h}^{2}} = \frac{1}{h^{2}}+P(X)+O(h^{2}).
\end{equation*}

\begin{proposition}\label{lift}
Let $A$ be a solution of
\begin{equation*}
 \left\{\begin{array}{ll}
 -\Delta_{X} A+(P-\nu)A = b+\gamma A^{2},\quad A > 0&\text{in }D,\\
 A = 0&\text{on }\partial D .
 \end{array}\right.
\end{equation*}
Assume that, for some $J \geq 1$,
\begin{equation}\label{J}
 (-\Delta_{X}+P-\nu-2\gamma A)J \geq 3\quad \text{in }D,
\end{equation}
and that $A,J,\nabla A,\nabla J,\Delta A,\Delta J$ are bounded.
Then, for $h > 0$ small, the problem
\begin{equation}\label{real}
 \left\{\begin{array}{ll}
 -\Delta U = (h^{-2}+\nu)U+\dfrac{\pi}{4}b+
               \dfrac{3\pi}{8}\gamma U^{2} =:f_{h}(U)&\text{in }\Omega_{h},\\[4pt]
 U = 0&\text{on }\partial\Omega_{h}
 \end{array}\right.
\end{equation}
has a positive solution such that
\begin{equation*}
 \left\|U-A(X)\cos \frac{z}{h}\right\|_{L^{\infty}(\Omega_{h})} \leq Ch^{2},
 \qquad \lambda_{1}(-\Delta - f_{h}'(U)) \geq c > 0,
\end{equation*}
where $c,C$ are independent of $h$.
\end{proposition}

\begin{proof}
Let
\begin{equation*}
 r = \frac{z}{ha_{h}(X)},\qquad
 I = \left(-\frac{\pi}{2},\frac{\pi}{2}\right),\qquad \chi(r) = \cos r .
\end{equation*}
The constants in \eqref{real} are fixed by the first mode in $I$.
Indeed,
\begin{equation*}
 \frac{\displaystyle\int_{I}\chi^{2}\,{\rm d}r}
      {\displaystyle\int_{I}\chi\,{\rm d}r} = \frac{\pi}{4},\qquad
 \frac{\displaystyle\int_{I}\chi^{2}\,{\rm d}r}
      {\displaystyle\int_{I}\chi^{3}\,{\rm d}r} = \frac{3\pi}{8}.
\end{equation*}
For each $t \in \mathbb{R}$ we can therefore solve
\begin{equation*}
 \begin{cases}
 \displaystyle -\frac{\partial^{2} Z}{\partial r^{2}}-Z
 = b\left(\frac{\pi}{4}-\chi\right)+\gamma t^{2}
          \left(\frac{3\pi}{8}\chi^{2}-\chi\right),&r \in I,\\[6pt]
 \displaystyle Z(t,\pm \pi/2) = 0,\qquad \int_{I} Z(t,r)\chi(r)\,{\rm d}r = 0 .
 \end{cases}
\end{equation*}
The solution is unique, smooth in $r$ and quadratic in $t$.
In particular $|Z(t,r)| \leq C\chi(r)$ for bounded $t$.

For $T = T(X)$ let $W = T\chi+h^{2}Z(T,r)$. At fixed $z$,
\begin{equation*}
 |\nabla_{X} r|+|\Delta_{X} r| \leq Ch^{2} .
\end{equation*}
Using the equation for $Z$ we obtain
\begin{equation}\label{res}
 -\Delta W-f_{h}(W)
 = \big[(-\Delta_{X}+P-\nu)T-b-\gamma T^{2}\big]\chi+O(h^{2})
\end{equation}
provided $T,\nabla T,\Delta T$ are bounded.
The error in \eqref{res} need not vanish with $\chi$. For this
reason we use the identity
\begin{equation*}
 \left(-\frac{\partial^{2}}{\partial r^{2}}-1\right)\sin^{2}r = 1-3\chi^{2} .
\end{equation*}
Let
\begin{equation*}
 T_{\pm } = A \pm Kh^{2}J,\qquad
 U_{\pm } = T_{\pm } \chi+h^{2} Z(T_{\pm } ,r) \pm Kh^{4}\sin^{2}r .
\end{equation*}
For $K \geq 1$ and $Kh^{2} \leq 1$, it follows from \eqref{J} and
\eqref{res} that
\begin{align*}
 \pm \left(-\Delta U_{\pm } -f_{h}(U_{\pm } )\right)
 &\geq Kh^{2}(3\chi+1-3\chi^{2})-Ch^{2}-CK^{2}h^{4}\\
 &\geq (K-C-CK^{2}h^{2})h^{2} \geq \frac{K}{2} h^{2}
\end{align*}
if we first fix $K$ large and then take $h$ small.
As $J \geq 1$ and $|Z| \leq C\chi$, we have
\begin{equation*}
 U_{-}\leq 0 < U_{+} \quad \text{on }\partial\Omega_{h},\qquad
 \max\{0,U_{-}\} \leq U_{+}\quad \text{in }\Omega_{h} .
\end{equation*}
Iteration from the weak subsolution $\max\{0,U_{-}\}$ gives a positive
solution $U$ between $U_{-}$ and $U_{+}$. Since $|r-z/h| \leq Ch^{2}$,
this proves the first estimate.

For the second, let $w = U_{+}-U$. By convexity of $f_{h}$,
\begin{equation*}
 0 \leq w \leq CKh^{2},\qquad
 (-\Delta - f_{h}'(U))w \geq \frac{K}{2} h^{2} \geq cw .
\end{equation*}
In particular $w > 0$ in $\Omega_{h}$. For $\xi \in C_{c}^{\infty}(\Omega_{h})$,
\begin{equation*}
 \int_{\Omega_{h}}(f_{h}'(U)+c)\xi^{2}\,{\rm d}x
 \leq \int_{\Omega_{h}}\nabla w \cdot \nabla \left(\frac{\xi^{2}}{w}\right)\,{\rm d}x
 \leq \int_{\Omega_{h}}|\nabla \xi|^{2}\,{\rm d}x .
\end{equation*}
\end{proof}

\section{Proof of Theorem \ref{regular}}\label{peaks}

\subsection{Prescribing the maxima}

In Lemma~\ref{curve} take $d = n-2$. Choose $\sigma > 0$ so that
\eqref{stableball} holds for $|s| \leq \sigma$ and $H$ close to $H_{*}$.
For $M$ smooth, with $\|M-H_{*}\|_{C^{2}[-\sigma,\sigma]}$ small, we have
\begin{align*}
 \frac{\mathrm{d}^{2}}{\mathrm{d}s^{2}}q(s,M(s))
   &= q_{ss}+2q_{sH}M'+q_{HH}(M')^{2}+q_{H} M'' > 0,\\
 \max_{x \in B}V(x,s,M(s))&= V(0,s,M(s)) = M(s).
\end{align*}
Thus $P(x,s)+q(s,M(s))$ is convex in $(x,s)$.
Adding the same constant to this potential and to $\nu$ we may
assume that both are positive.

Take pairwise disjoint closed intervals $J_{i} \subset (-\sigma/2,\sigma/2)$.
Choose $\psi_{i} \in C_{c}^{\infty}(\mathrm{int}\,J_{i})$, $\psi_{i} \geq 0$,
$\max\psi_{i} = 1$, $i = 1,\ldots,k$. Let
\begin{equation}\label{heights}
 M(s) = H_{*}+\delta \sum_{i = 1}^{k}(1+t_{i})\psi_{i}(s),\qquad
 t_{1} = 0,\quad |t_{i}| \leq 1/4\quad (2 \leq i \leq k).
\end{equation}
Fix $\delta > 0$ small. Apply Lemma~\ref{long} with this potential
and make the change of variables $s = \tau y$. In Proposition~\ref{lift}
take
\begin{equation*}
 X = (x,y),\qquad D = B \times \left(-\frac{\sigma}{\tau},\frac{\sigma}{\tau}\right),
 \qquad P_{D}(X) = P(x,\tau y)+q(\tau y,M(\tau y)),
\end{equation*}
with the same additive constant as above. For $J$ in the proof
of Lemma~\ref{long}, we have $A-V \leq C\tau^{2}$ and
\begin{align*}
 (-\Delta_{X}+P_{D}-\nu-2\gamma A)J
 &= L_{s}J-\tau^{2}J_{ss}+2\gamma(V-A)J\\
 &\geq 1-C\tau^{2} \geq \frac{1}{2} .
\end{align*}
Thus $6J$ satisfies \eqref{J}. For fixed $\tau$, $|\Delta_{X} A| \leq C$.
If $l$ is the distance to a supporting plane of $D$, comparison gives
$A \leq Cl(2\,\mathrm{diam}\,D-l)$. In particular,
\begin{equation*}
 0 \leq A(X) \leq C\,\mathrm{dist}(X,\partial D),\qquad
 \|\nabla_{X} A\|_{L^{\infty}(D)} \leq C
\end{equation*}
by the interior gradient estimate. These bounds are uniform in $t_{i}$.

Let $B_{i} = \max_{\tau y \in J_{i}}U(x,y,z)$. By \eqref{longest} and
Proposition~\ref{lift}, for $\tau$ small and then $h$ small,
\begin{equation}\label{strips}
 \begin{aligned}
 \left|B_{i}-H_{*}-\delta(1+t_{i})\right|&< \frac{\delta}{16},\qquad 1 \leq i \leq k,\\
 U(x,y,z)&< H_{*}+\frac{\delta}{16}
       \qquad \text{if }\tau y \notin \bigcup_{i = 1}^{k}\mathrm{int}\,J_{i} .
 \end{aligned}
\end{equation}
Indeed, at $x = z = 0$, $\psi_{i}(\tau y) = 1$ we have
\begin{equation*}
 U(0,y,0) \geq H_{*}+\delta(1+t_{i})
       -C\left(\tau^{2}+\exp\left(-\frac{c\sigma}{2\tau}\right)+h^{2}\right).
\end{equation*}

\subsection{Smooth approximation}

We keep $h,\tau$ fixed. In the notation of Proposition~\ref{lift},
\begin{align*}
 \Omega_{h}&= \{(X,z):\max_{1 \leq j \leq 4}g_{j}(X,z) < 0\},\\
 g_{1}(X,z)&= |x|^{2}-1,\qquad
 g_{2}(X,z) = \frac{\tau^{2}y^{2}}{\sigma^{2}}-1,\\
 g_{3}(X,z)&= \frac{2z}{\pi h}-a_{h}(X),\qquad
 g_{4}(X,z) = -\frac{2z}{\pi h}-a_{h}(X).
\end{align*}
The $g_{j}$ are smooth and convex near $\overline{\Omega}_{h}$.
We approximate $\Omega_{h}$ from within by
\begin{equation*}
 \left\{(X,z) \in \Omega_{h}:\
 \epsilon\log\left(\sum_{j = 1}^{4}\exp\left(\frac{g_{j}(X,z)}{\epsilon}\right)\right)
       +\epsilon\left(|X|^{2}+z^{2}\right) < 0\right\}.
\end{equation*}
The new boundary is regular and uniformly convex. Indeed,
the defining function is negative at the origin and
\begin{align*}
 \max_{j} g_{j}
 &\leq\epsilon\log\sum_{j=1}^{4} e^{g_{j}/\epsilon}
 \leq\max_{j} g_{j}+\epsilon\log4,\\
 D^{2}\left(\epsilon\log\sum_{j=1}^{4} e^{g_{j}/\epsilon}\right)
 &\geq \frac{\sum_{j=1}^{4} e^{g_{j}/\epsilon}D^{2}g_{j}}
              {\sum_{j=1}^{4} e^{g_{j}/\epsilon}}\geq0 .
\end{align*}

Write $f=f_{h}$. Iteration from zero in the smaller domain gives
\begin{align*}
 -\Delta U_{\epsilon}=f(U_{\epsilon}),\qquad
 0<U_{\epsilon}\leq U
 &\quad\Longrightarrow\quad f'(U_{\epsilon})\leq f'(U),\\
 \lambda_{1}(-\Delta-f'(U_{\epsilon}))
 &\geq\lambda_{1}(-\Delta-f'(U))\geq c>0 .
\end{align*}
For two strictly stable solutions $u,v$ on the same domain,
\begin{align*}
 -\Delta(v-u)-f'(u)(v-u)&=\frac{3\pi\gamma}{8}(v-u)^{2}\geq0,\\
 -\Delta(u-v)-f'(v)(u-v)&=\frac{3\pi\gamma}{8}(u-v)^{2}\geq0.
\end{align*}
The maximum principle gives $v-u\geq0$ and $u-v\geq0$.

Extend by zero. The supporting plane estimate used for $A$ gives
\begin{equation*}
 \|\Delta U_{\epsilon}\|_{L^{\infty}(\{U_{\epsilon}>0\})}
 +\sup_{U_{\epsilon}(X,z)>0}\frac{U_{\epsilon}(X,z)}
       {\mathrm{dist}((X,z),\partial\{U_{\epsilon}>0\})}\leq C .
\end{equation*}
As the parameters converge, interior estimates give subsequential
convergence in the uniform norm. The limit solves the Dirichlet problem
in the limit domain. Testing on compact subsets gives the same
eigenvalue bound. Thus uniqueness gives continuity in $t_{2},\ldots,t_{k}$
and, by compactness,
\begin{equation*}
 \lim_{\epsilon\downarrow0}
 \max_{(t_{2},\ldots,t_{k})\in[-1/4,1/4]^{k-1}}
 \|U_{\epsilon}-U\|_{L^{\infty}(\mathbb{R}^{n})}=0.
\end{equation*}

Now fix $\epsilon$ small. By \eqref{strips},
\begin{align*}
 \max_{1 \leq i \leq k}\left|B_{i}-H_{*}-\delta(1+t_{i})\right|
     &< \frac{\delta}{12},\qquad
 B_{i} = \max_{\tau y \in J_{i}}U_{\epsilon}(x,y,z),\\
 \sup_{\tau y \notin \bigcup_{i}\mathrm{int}\,J_{i}} U_{\epsilon}(x,y,z)
     &\leq H_{*}+\frac{\delta}{12}.
\end{align*}
Since $t_{1} = 0$, the continuous map
\begin{equation*}
 (t_{2},\ldots,t_{k})\longmapsto
 \left(t_{2}-\frac{B_{2}-B_{1}}{\delta},\ldots,t_{k}-\frac{B_{k}-B_{1}}{\delta}\right)
\end{equation*}
takes $[-1/4,1/4]^{k-1}$ into $[-1/6,1/6]^{k-1}$.
At a fixed point, $B_{1} = \cdots = B_{k} = \max U_{\epsilon}$.

\subsection{Reduction to the axis}

Write $u,\Omega$ for the solution and domain just obtained.
For any coordinate $x_{j}$ transverse to the $y$-axis, uniqueness gives
symmetry across $x_{j}=0$. By convexity the outer normal satisfies
$x_{j}\nu_{j}\geq0$. Differentiating gives
\begin{equation*}
 \begin{cases}
 (-\Delta-f'(u))u_{x_{j}}=0&\text{in }\Omega\cap\{x_{j}>0\},\\
 u_{x_{j}}=\nu_{j}\partial_{\nu} u\leq0&\text{on }\partial\Omega\cap\{x_{j}>0\},\\
 u_{x_{j}}=0&\text{on }\Omega\cap\{x_{j}=0\}.
 \end{cases}
\end{equation*}
Since $\nu_{j}>0$ somewhere, the maximum principle and Hopf's lemma yield
\begin{equation*}
 u_{x_{j}}<0\quad(x_{j}>0),\qquad u_{x_{j}x_{j}}<0\quad(x_{j}=0).
\end{equation*}
All maxima thus lie on $x=z=0$, where the Hessian is diagonal.
There are finitely many, since $u(0,y,0)$ is analytic \cite{Morrey}
and vanishes at the ends.

\smallskip
\noindent\textit{Variation of the boundary.}\enspace
Use a normal displacement $t\zeta$, $\zeta\in C^{\infty}(\partial\Omega)$,
extended by zero outside a boundary collar. After pullback the implicit
function theorem applies since $\lambda_{1}(-\Delta-f'(u))>0$.
Write $w=\partial_{t} u_{t}|_{t=0}$ at fixed interior points. We have
\begin{align*}
 -\Delta u_{t}=f(u_{t})
 &\quad\Longrightarrow\quad -\Delta w=f'(u)w\quad\text{in }\Omega,\\
 u_{t}(p+t\zeta(p)\nu(p))=0
 &\quad\Longrightarrow\quad w=-\zeta\,\partial_{\nu} u\quad\text{on }\partial\Omega .
\end{align*}

For distinct axial points $p_{i}$, the values
\begin{equation*}
 \left(w(p_{i}),\frac{\partial w}{\partial y}(p_{i}),
                  \frac{\partial^{2} w}{\partial y^{2}}(p_{i})\right)_{i}
\end{equation*}
may be prescribed by a symmetric $\zeta$. In fact, if
\begin{equation*}
 T\in\operatorname{span}\left\{\delta_{p_{i}},\partial_{y}\delta_{p_{i}},
      \partial_{yy}\delta_{p_{i}}\right\}_{i},
 \qquad \langle T,w\rangle=0\quad\text{for every symmetric }\zeta ,
\end{equation*}
then $\langle T,w\rangle=0$ for every $\zeta$ by reflection.
Differentiating the Dirichlet Green function with respect to the pole gives
\begin{equation*}
 \left\{\begin{array}{ll}
 -\Delta Z-f'(u)Z=T&\text{in }\Omega,\\
 Z=0&\text{on }\partial\Omega .
 \end{array}\right.
\end{equation*}
Green's formula yields
\begin{equation*}
 0=\langle T,w\rangle=-\int_{\partial\Omega}w\,\partial_{\nu} Z\,{\rm d}S
 =\int_{\partial\Omega}\zeta\,\partial_{\nu} u\,\partial_{\nu} Z\,{\rm d}S,
 \qquad \zeta\in C^{\infty}(\partial\Omega).
\end{equation*}
Since $\partial_{\nu} u<0$, we have $\partial_{\nu} Z=0$.
Extend $Z$ by zero and $f'(u)$ as a bounded
function. By unique continuation \cite{A},
$\operatorname{supp}Z \subset \{p_{i}\}$.
Near any $p_{i}$, $Z$ is a sum of derivatives of $\delta_{p_{i}}$
\cite[Theorem~2.3.4]{Hor}. The highest order increases by two under
$-\Delta - f'(u)$, so only $\delta_{p_{i}}$ itself is possible.
As $\Delta\delta_{p_{i}}$ contains transverse derivatives, $Z = T = 0$.

Choose one maximum $p_{i}$ in each strip, $1 \leq i \leq k$.
Put $H = \max u$. By the claim and the implicit function theorem we
can choose a smooth symmetric variation with $u_{0} = u$ and
\begin{equation*}
 \left\{\begin{aligned}
 u_{\varepsilon}(p_{i})&= H,\qquad
 \frac{\partial u_{\varepsilon}}{\partial y}(p_{i}) = 0,\qquad
 \frac{\partial^{2} u_{\varepsilon}}{\partial y^{2}}(p_{i})
 = \frac{\partial^{2} u}{\partial y^{2}}(p_{i})-\varepsilon,\quad 1 \leq i \leq k,\\
 u_{\varepsilon}(p)&= H-\varepsilon
     \qquad \text{if }u(p) = H,\quad p \notin \{p_{1},\ldots,p_{k}\}.
 \end{aligned}\right.
\end{equation*}
Strict stability, positivity and uniform convexity persist.
By local $C^{2}$ convergence on the axis of $(u_{\varepsilon}-u)/\varepsilon$,
for the axial unit vector $e$ and $|t|$ small we have
\begin{align*}
 \frac{1}{\varepsilon}\frac{\partial^{2}}{\partial y^{2}}
     (u_{\varepsilon}-u)(p_{i}+te)&\leq -\frac{1}{2},\\
 u_{\varepsilon}(p_{i}+te)&\leq u(p_{i}+te)-\frac{\varepsilon t^{2}}{4}
                   \leq H-\frac{\varepsilon t^{2}}{4},\qquad 1 \leq i \leq k .
\end{align*}
Near each of the other maxima $u_{\varepsilon} \leq u-\varepsilon/2$.
Elsewhere $u_{\varepsilon} < H$ by uniform convergence.
The $p_{i}$ are therefore all the maxima. At each of them the Hessian
is diagonal with negative entries. This proves Theorem~\ref{regular}.
\hfill$\square$

The intervals $J_{i}$ may be chosen arbitrarily short. Up to similarity
we can approximate any $k$ distinct collinear points, since a dilation
by $\tau$ gives transverse diameters of order $\tau$.

\section{A common perturbation at the maxima}\label{prepare}

Let $n \geq 10$. In a domain as in Section~\ref{peaks}, suppose that
\begin{equation}\label{reg}
 \begin{cases}
 -\Delta h = f(h),\quad h > 0&\text{in }\Omega,\\
 h = 0&\text{on }\partial\Omega,
 \end{cases}
 \qquad \lambda_{1}(-\Delta - f'(h)) > 0 .
\end{equation}
Here $f$ is smooth with $f,f',f'' > 0$ on $[-d_{0},\infty)$, $d_{0} > 0$.
As in Section~\ref{peaks}, assume that
\begin{align*}
 \{x \in \Omega:h(x) = H\}&= \{x_{1},\ldots,x_{k}\},\qquad
 H = \max_{\overline{\Omega}}h,\qquad b = f(H),\\
 P_{i}&= -\frac{1}{b}D^{2}h(x_{i}) > 0,\qquad
 \operatorname{tr}P_{i} = 1,\qquad 1 \leq i \leq k .
\end{align*}
The $x_{i}$ lie on the axis. From now on $x,y \in \mathbb{R}^{n}$.

We keep $f$ fixed and vary the domain symmetrically.
Since $\nabla h(x_{i})=0$, the derivatives of the critical values are
\begin{align*}
 \left.\frac{{\rm d}}{{\rm d}t}h_{t}(x_{i}(t))\right|_{t=0}
 &=w(x_{i})+\nabla h(x_{i})\cdot x_{i}'(0)=w(x_{i}),\\
 \left.\frac{{\rm d}}{{\rm d}t}\big(h_{t}(x_{1}(t))-h_{t}(x_{i}(t))\big)\right|_{t=0}
 &=w(x_{1})-w(x_{i}),\qquad 2\leq i\leq k .
\end{align*}
By Section~\ref{peaks} this differential is onto $\mathbb{R}^{k-1}$.
Use the implicit function theorem with
\begin{equation}\label{diff}
 s=(s_{2},\ldots,s_{k}),\qquad
 s_{i}=H_{1}(s)-H_{i}(s),\qquad H_{i}(s)=h_{s}(x_{i}(s)),\quad 1\leq i\leq k .
\end{equation}
Here $s_{1}=0$. In the perturbed domains $\Omega_{s}$, for $|s|$ small,
\begin{align*}
 -\Delta h_{s}=f(h_{s})\quad\text{in }\Omega_{s},&\qquad
 h_{s}=0\quad\text{on }\partial\Omega_{s},\\
 \lambda_{1}(-\Delta-f'(h_{s}))&\geq\frac{1}{2}\lambda_{1}(-\Delta-f'(h))>0.
\end{align*}
Pullback fixes a neighborhood of the maxima and gives uniform estimates.
We often omit $s$
in $\Omega_{s}$ and use the maximum norm for the parameters.

\begin{proposition}\label{round}
For every $\delta > 0$ we may change the domain and $f$ so that
\eqref{reg} holds with $k$ nondegenerate absolute maxima and
$\max_{i}\|P_{i}-I/n\| < \delta$. The changes in the domain and in the
positions of the maxima can be made arbitrarily small.
\end{proposition}

\begin{proof}
We change $f$ only for $t>H_{1}(s)-br^{2}$.
Keep the $P_{i}$ in a fixed compact subset of $\{P > 0:\operatorname{tr} P = 1\}$.
The constants in $O(\eta^{2})$ depend only on this set and $n,k$.
For fixed data and $\eta$, the terms $o_{r}(1)$ are uniform in
$|\tau| \leq B\eta$.

\smallskip
\noindent\textit{Perturbation of the source.}\enspace
For $m$ as in Section~\ref{ball}, let $g(t) = m(2t+1)$. Then
\begin{equation*}
 g(t) = 0\ \ (t \leq -1),\quad g(0) = 1,\quad
 0 \leq g'\leq 2,\quad g''\geq 0 .
\end{equation*}
Take $s = br^{2}\tau$, $\tau_{1} = 0$, $|\tau| \leq B\eta$. Put
\begin{equation*}
 \widehat{f}_{s}(t) = f(t)+\eta b\,g\left(\frac{t-H_{1}(s)}{br^{2}}\right),
 \qquad \widehat{h}_{s} = h_{s}+br^{2} W .
\end{equation*}
Set
\begin{align*}
 L_{s}&= -\Delta - f'(h_{s}),\qquad T_{s} = (h_{s}-H_{1}(s))/(br^{2}),\\
 N_{s}(v)&= f(h_{s}+v)-f(h_{s})-f'(h_{s})v .
\end{align*}
The Dirichlet problem for $W$ then reduces to
\begin{equation}\label{perturb}
 W = L_{s}^{-1}\left(\frac{N_{s}(br^{2} W)}{br^{2}}
              +\frac{\eta}{r^{2}}g(T_{s}+W)\right).
\end{equation}
If $\|W\|_{\infty} \leq A\eta$ and $(A+B)\eta$ is small, the estimate
$H_{i}(s)-h_{s}(x) \geq cb|x-x_{i}(s)|^{2}$ near each maximum and the strict inequality
away from the maxima imply
\begin{equation*}
 \begin{gathered}
  0 \leq g(T_{s}+W) \leq 2\mathbf{1}_{E_{r}},\qquad
 0 \leq g'(T_{s}+W) \leq \|g'\|_{\infty} \mathbf{1}_{E_{r}},\\
 E_{r} = \bigcup_{i} B_{Kr}(x_{i}(s)).
 \end{gathered}
\end{equation*}
Here $K$ depends only on $n$ and the compact set above.
Let $G_{D}$ be the Dirichlet inverse of $-\Delta$.
Newtonian comparison gives
\begin{equation*}
 0 \leq G_{D}\mathbf{1}_{E_{r}}(x) \leq C\int_{E_{r}}|x-y|^{2-n}\,{\rm d}y
 \leq Cr^{2}\sum_{i = 1}^{k}\left(1+\frac{|x-x_{i}(s)|}{r}\right)^{2-n}.
\end{equation*}
In particular,
\begin{equation*}
 0 \leq r^{-2}G_{D}\mathbf{1}_{E_{r}} \leq C_{K},\quad
 r^{-2}G_{D}\mathbf{1}_{E_{r}} \to 0\ \text{a.e.},\quad
 L_{s}^{-1} = G_{D}+L_{s}^{-1}f'(h_{s})G_{D} .
\end{equation*}
For $p > n/2$, dominated convergence gives
\begin{equation*}
 \frac{1}{r^{2}}\left\|(L_{s}^{-1}-G_{D})\mathbf{1}_{E_{r}}\right\|_{\infty}
 \leq C\|f'(h_{s})\|_{\infty}
       \left\|r^{-2}G_{D}\mathbf{1}_{E_{r}}\right\|_{L^{p}(\Omega)} = o_{r}(1).
\end{equation*}
Hence
\begin{equation}\label{green}
 0 \leq L_{s}^{-1}\mathbf{1}_{E_{r}} \leq (C_{K}+o_{r}(1))r^{2}.
\end{equation}
Choose $A > 8(C_{K}+1)$, $B > 2A$. For $\|W\|_{\infty} \leq A\eta$ we have
\begin{align*}
 \frac{\eta}{r^{2}}\|L_{s}^{-1}g(T_{s})\|_{\infty}
   &\leq 2\eta(C_{K}+o_{r}(1)) \leq \frac{A\eta}{2},\\
 \|N_{s}'(br^{2}W)\|_{\infty}
   &= \|f'(h_{s}+br^{2}W)-f'(h_{s})\|_{\infty} \leq Cbr^{2}A\eta,\\
 \frac{\eta}{r^{2}}\|L_{s}^{-1}g'(T_{s}+W)\|_{\infty}
   &\leq \eta\|g'\|_{\infty}(C_{K}+o_{r}(1)).
\end{align*}
The Lipschitz constant of the map in \eqref{perturb} is at most
\begin{equation*}
 Cbr^{2}A\eta+\eta\|g'\|_{\infty}(C_{K}+o_{r}(1)) \leq \frac{1}{2}
\end{equation*}
by positivity of $L_{s}^{-1}$. Here $\eta$ is fixed small, then $r$
is taken small. Thus we have a unique fixed point in the ball.
It is nonnegative since $N_{s} \geq 0$. Uniqueness gives the symmetries
and contraction after pullback gives continuity in $\tau$.

For strict stability note that the derivative at this fixed point
is $L_{s}^{-1}D$, with
\begin{align*}
 D&= \widehat{f}_{s}'(\widehat{h}_{s})-f'(h_{s})\\
  &= f'(h_{s}+br^{2}W)-f'(h_{s})+\frac{\eta}{r^{2}}g'(T_{s}+W) \geq 0 .
\end{align*}
Were $\lambda_{1}(L_{s}-D) \leq 0$, the positive first eigenfunction
$\xi$ would satisfy
\begin{equation*}
 0 < \xi \leq L_{s}^{-1}(D\xi),\qquad
 \|\xi\|_{L^{\infty}(\Omega_{s})}
 \leq \|L_{s}^{-1}(D\xi)\|_{L^{\infty}(\Omega_{s})}
 \leq \frac{1}{2}\|\xi\|_{L^{\infty}(\Omega_{s})} ,
\end{equation*}
which is impossible.

\smallskip
\noindent\textit{The critical values.}\enspace
In the variables $x = x_{i}(s)+ry$, let
\begin{equation*}
 W_{i}(y) = W(x_{i}(s)+ry),\qquad
 T_{i}(y) = \frac{h_{s}(x_{i}(s)+ry)-H_{i}(s)}{br^{2}},\qquad c_{i} = -\tau_{i} .
\end{equation*}
Then $T_{i} \to -y^{T}P_{i} y/2$ in $C^{\infty}_{\mathrm{loc}}(\mathbb{R}^{n})$ and
\begin{align*}
 -\Delta W_{i}(y)
 &= \eta\,g\big(T_{i}(y)+c_{i}+W_{i}(y)\big)\\
 &\quad +r^{2} W_{i}(y)\int_{0}^{1}
    f'\left(h_{s}(x_{i}(s)+ry)+tbr^{2} W_{i}(y)\right)\,{\rm d}t .
\end{align*}
By the interior estimates, for $p > n$,
\begin{equation*}
 \|W_{i}\|_{W^{2,p}(B_{3K})}+\|W_{i}\|_{C^{3}(B_{2K})} \leq C\eta .
\end{equation*}
In view of the factor $r^{2}$, the same $C$ works for all the data
if $r$ is chosen small enough for each family. In particular,
\begin{equation*}
 D^{2}(T_{i}+W_{i}) \leq -c I\quad \text{in }B_{2K},\qquad
 \max_{\partial B_{2K}}(T_{i}+W_{i}) < 0 \leq (T_{i}+W_{i})(0).
\end{equation*}
At the unique maximum $y_{i}$ of $T_{i}+W_{i}$ in $B_{2K}$,
\begin{align*}
 |y_{i}|&\leq C|\nabla W_{i}(0)| \leq C\eta,\\
 \widehat{H}_{i}-H_{i}(s)& := \widehat{h}_{s}(x_{i}(s)+ry_{i})-H_{i}(s)
 = br^{2}(T_{i}+W_{i})(y_{i}) \in [0,A\eta br^{2}].
\end{align*}
By the quadratic bound near the $x_{i}(s)$ and the gap elsewhere,
\begin{equation*}
 \sup_{\Omega_{s} \setminus \bigcup_{i = 1}^{k} B_{2Kr}(x_{i}(s))}
     \widehat{h}_{s} < \max_{1 \leq i \leq k}H_{i}(s).
\end{equation*}
It follows from \eqref{diff} that
\begin{align*}
 \left|\frac{\widehat{H}_{1}-\widehat{H}_{i}}{br^{2}}-\tau_{i}\right|
 &= \frac{|(\widehat{H}_{1}-H_{1}(s))-(\widehat{H}_{i}-H_{i}(s))|}{br^{2}}\\
 &\leq 2A\eta < B\eta,\qquad i = 2,\ldots,k.
\end{align*}
As in Section~\ref{peaks}, apply Brouwer's theorem to
\begin{equation*}
 (\tau_{i})_{i = 2}^{k}\longmapsto
 \left(\tau_{i}-\frac{\widehat{H}_{1}-\widehat{H}_{i}}{br^{2}}\right)_{i = 2}^{k} .
\end{equation*}
At a fixed point $\widehat{H}_{1} = \cdots = \widehat{H}_{k}$. We keep this
domain and source and repeat \eqref{diff} at the next step.

\smallskip
\noindent\textit{The normalized Hessians.}\enspace
At this fixed point we claim that
\begin{align}
 \widehat{P}_{i}&= \frac{P_{i}+\eta \mathcal{B}(P_{i})}{1+\eta}
                  +O(\eta^{2})+o_{r}(1),  \label{update}\\
 \mathcal{B}(P)&= \int_{\mathbb{S}^{n-1}}
 \frac{\theta \otimes (P\theta)}{\theta^{T}P\theta}
                        \,{\rm d}\bar{S}(\theta),  \notag
\end{align}
where $d\bar{S}$ denotes normalized surface measure. Passing to a subsequence,
$W_{i} \to W_{i}^*$ in $C^{2}_{\mathrm{loc}}(\mathbb{R}^{n})$ and $c_{i} \to c_{i}^*$. As
$\min_{i \ne j}|x_{i}(s)-x_{j}(s)|/r \to \infty$,
\begin{equation*}
 -\Delta W_{i}^* = \eta g(-y^{T}P_{i} y/2+c_{i}^*+W_{i}^*) =:\eta \rho_{i},
 \qquad \operatorname{supp}\rho_{i} \subset \overline{B}_{K} .
\end{equation*}
We normalize the Newtonian potential by
\begin{equation*}
 \mathcal{N} f(y) = \frac{1}{(n-2)|\mathbb{S}^{n-1}|}
             \int_{\mathbb{R}^{n}}\frac{f(z)}{|y-z|^{n-2}}\,{\rm d}z .
\end{equation*}
Then $W_{i}^*-\eta \mathcal{N}\rho_{i}$ is bounded and harmonic on $\mathbb{R}^{n}$,
hence constant. With $\rho_{P} = g(-y^{T}Py/2)$,
\begin{equation*}
 \|\rho_{i}-\rho_{P_{i}}\|_{C^{0,\alpha}} \leq C\eta,\quad
 -D^{2}W_{i}^*(0) = -\eta D^{2}\mathcal{N}\rho_{P_{i}}(0)+O(\eta^{2})
 \qquad (0 < \alpha < 1).
\end{equation*}
Using $\nabla \rho_{P}(y) = -g'(-y^{T}Py/2)Py$ we obtain
\begin{align*}
 -D^{2}\mathcal{N}\rho_{P}(0)
 &= \frac{1}{|\mathbb{S}^{n-1}|}\int_{\mathbb{R}^{n}}
 \frac{y \otimes (Py)}{|y|^{n}}g'(-y^{T}Py/2)\,{\rm d}y\\
 &= \int_{\mathbb{S}^{n-1}}\theta \otimes (P\theta)
   \left(\int_{0}^{\infty} t\,g'(-t^{2}\theta^{T}P\theta/2)\,{\rm d}t\right)\,{\rm d}\bar{S}
 = \mathcal{B}(P),
\end{align*}
since $g(0)-g(-\infty) = 1$. The bound is the same for every subsequential limit. Since
$|y_{i}| \leq C\eta$, the $C^{3}$ estimate gives
\begin{align*}
 \|D^{2}W_{i}(y_{i})-D^{2}W_{i}(0)\|&\leq C\eta|y_{i}| = O(\eta^{2}),\\
 -b^{-1}D^{2}\widehat{h}_{s}(x_{i}(s)+ry_{i})&= P_{i}+\eta \mathcal{B}(P_{i})+O(\eta^{2})+o_{r}(1),\\
 b^{-1}\widehat{f}_{s}(\widehat{H}_{i})&= 1+\eta g(O(\eta))+o_{r}(1)
 = 1+\eta+O(\eta^{2})+o_{r}(1).
\end{align*}
Division proves \eqref{update}.

\smallskip
\noindent\textit{Iteration.}\enspace
For $P > 0$, $\operatorname{tr} P = 1$, set $J(P) = -\log \det(nP) \geq 0$.
Taylor's formula and \eqref{update} give
\begin{align*}
 J(\widehat{P}_{i})-J(P_{i})
 &=-\eta\operatorname{tr}\big(P_{i}^{-1}(\mathcal{B}(P_{i})-P_{i})\big)
       +O(\eta^{2})+o_{r}(1)\\
 &=-\eta D(P_{i})+O(\eta^{2})+o_{r}(1),\\
 D(P)&=\operatorname{tr}(P^{-1}\mathcal{B}(P))-n
 =\int_{\mathbb{S}^{n-1}}\frac{{\rm d}\bar{S}(\theta)}{\theta^{T}P\theta}-n .
\end{align*}
By Jensen's inequality,
\begin{equation*}
 D(P)+n\geq
 \left(\int_{\mathbb{S}^{n-1}}\theta^{T}P\theta\,{\rm d}\bar{S}(\theta)\right)^{-1}
 =\frac{n}{\operatorname{tr}P}=n,\quad
 D(P)=0\ \Longleftrightarrow\ P=\frac{1}{n}I.
\end{equation*}
Since $\det P = n^{-n}e^{-J(P)}$, the sublevels of $J$ are compact.
On the sublevel given by the initial sum $\sum_{i} J(P_{i})$ plus one,
\begin{equation*}
 \inf\left\{D(P):\left\|P-\frac{1}{n} I\right\| \geq \delta\right\} > 0.
\end{equation*}
Fix $\eta > 0$ small. At each step take $r$ so small that
$|o_{r}(1)| \leq \eta^{2}$. We then have
\begin{equation*}
 \max_{1 \leq i \leq k}\left\|P_{i}-\frac{1}{n} I\right\| \geq \delta
 \quad \Longrightarrow \quad
 0 \leq \sum_{i = 1}^{k} J(\widehat{P}_{i})
 \leq \sum_{i = 1}^{k} J(P_{i})-c_{\delta}\eta .
\end{equation*}
Only finitely many steps are possible. Both the change of domain
and the displacements can be made arbitrarily small at each step.
\end{proof}

\section{One nonlinearity for all the singularities}\label{match}

\begin{proposition}\label{sing}
Let $n \geq 10$. Under the assumptions of Section~\ref{prepare}, suppose
\begin{equation*}
 \max_{1 \leq i \leq k}\left\|P_{i}-\frac{1}{n} I\right\| < \delta_{n,k},
\end{equation*}
where $\delta_{n,k} > 0$ is sufficiently small. For all small $\ell > 0$
there are $s$ as in \eqref{diff}, $|s| = O(\ell^{2})$, and a smooth
function $F$ such that
\begin{equation*}
 F,F',F'' > 0\quad \text{on }[0,\infty),\quad
 F(t) = Ae^{t/L}\quad \text{for large }t,\quad A > 0,\quad L = b\ell^{2} .
\end{equation*}
There is a weak solution $U$ with
\begin{equation*}
 \left\{\begin{array}{ll}
 -\Delta U = F(U) \in L^{2}(\Omega_{s}),\quad U > 0&\text{in }\Omega_{s},\\
 U \in H^{1}_{0}(\Omega_{s}),\qquad
 \Sigma(U) = \{q_{1},\ldots,q_{k}\},& q_{i} \to x_{i}\quad (\ell \downarrow 0).
 \end{array}\right.
\end{equation*}
All $q_{i}$ lie on the axis. Both stability estimates of
Theorem~\ref{main} hold. For some $\beta > 0$,
\begin{equation}\label{expansion}
 U(x) = -2L\log|x-q_{i}|+L\log \frac{2(n-2)L}{A}
          +O(|x-q_{i}|^{\beta})\quad (x \to q_{i}).
\end{equation}
\end{proposition}

\subsection{The radial solution}

Put $m = n-2$ and $c_{n} = 2m$. We join a logarithm at zero to a
quadratic function at infinity. We seek $G$ smooth, $G,G',G''\geq 0$,
and $v$ decreasing, with
\begin{align}
 v(r)&= -r^{2}/(2n)+\mathcal{N}(G(v))(r),\qquad
           0 \leq V(r) := G'(v(r)) \leq c_{n}/r^{2},  \label{profile}\\
 v(r)&= -2\log r+c_{*}\quad (r < t_{0}),\qquad
 v(r) = -r^{2}/(2n)+d_{*}r^{-m}\quad (r > t_{1}).  \label{ends}
\end{align}
Mollify $\max(1,t)$ with a nonnegative even kernel of mass one supported in
$(-1/2,1/2)$. The resulting function $P$ satisfies
\begin{equation*}
 P \geq \max(1,t),\quad 0 \leq P'\leq 1,\quad P''\geq 0,\qquad
 P(t) = \begin{cases}1&t \leq 1/2,\\ t&t \geq 3/2.\end{cases}
\end{equation*}
For $x(r) = c_{n}/r^{2}$, $x(t_{0}) = 3/2$, $x(t_{1}) = 1/2$, set
\begin{equation*}
 v = -r^{2}/(2n)+\mathcal{N}(P(x)-1).
\end{equation*}
As $P(x)-1$ is integrable and supported in $\overline{B}_{t_{1}}$,
\begin{align*}
 -\Delta v&= P(x),\\
 Z(r) = -\frac{1}{2} rv'(r)
 &= \frac{1}{2r^{n-2}}\int_{0}^{r} t^{n-1}P(x(t))\,{\rm d}t\\
 &= \frac{1}{2}\int_{0}^{1} s^{n-1}r^{2}P(x(rs))\,{\rm d}s
   \geq \frac{c_{n}}{2(n-2)} = 1,\\
 Z'(r)&= r\int_{0}^{1}s^{n-1}\big(P(x(rs))-x(rs)P'(x(rs))\big)\,{\rm d}s \geq 0 .
\end{align*}
For $r < t_{0}$ we have $Z = 1$. For $r > t_{1}$ the potential is radial, harmonic and
vanishes at infinity, proving \eqref{ends}. Since $v$ decreases from $+\infty$
to $-\infty$, we may define
\begin{equation*}
 1+G(v(r)) = P(x(r)),\qquad
 G'(v(r)) = \frac{x(r)P'(x(r))}{Z(r)} \leq x(r).
\end{equation*}
The numerator $xP'(x)$ is nonincreasing in $r$, while $Z$ is
nondecreasing. Since $v' < 0$, we get $G''\geq 0$. Furthermore,
\begin{equation*}
 G(t) = 0\quad (t \leq s_{c} := v(t_{1})),\qquad
 1+G(t) = c_{n}e^{t-c_{*}}\quad (t \geq v(t_{0})).
\end{equation*}

\subsection{The linearized integral equation}

Fix $R > 2t_{1}+2$ so large that
\begin{equation}\label{choiceR}
 |d_{*}|R^{-m} < 1/4,\qquad -R^{2}/(16n)+5 < s_{c},\qquad v(R/2) < s_{c}-2.
\end{equation}
Choose $0 < \beta < 1$ with $\beta(\beta+m) < 4$. On $\overline{B}_{R} \setminus \{0\}$
use the spaces
\begin{align*}
 X_{\gamma}&= \{u \in C(\overline{B}_{R} \setminus \{0\}):
        \|u\|_{\gamma} := \sup_{0 < |y| \leq R}|y|^{-\gamma}|u(y)| < \infty\},\\
 Y_{\beta}&= \mathbb{R}\oplus X_{\beta},\qquad
 \|u\|_{Y_{\beta}} = |u(0)|+\|u-u(0)\|_{\beta} .
\end{align*}
Densities are extended by zero off $B_{R}$. We have
\begin{equation}\label{newtest}
 \|\mathcal{N} f\|_{Y_{\beta}} \leq C_{R}\|f\|_{\beta-2}.
\end{equation}
In fact, $|\mathcal{N} f(0)| \leq C R^{\beta}\|f\|_{\beta-2}/\beta$.
If $r = |y|$ and $|z| \geq 2r$, then
$\big||y-z|^{-m}-|z|^{-m}\big| \leq Cr|z|^{-m-1}$. Thus
\begin{align*}
 &|\mathcal{N} f(y)-\mathcal{N} f(0)|\\
 &\quad\leq C\|f\|_{\beta-2}\left(
 \int_{|z| < 2r}(|y-z|^{-m}+|z|^{-m})|z|^{\beta-2}\,{\rm d}z
   +r\int_{2r}^{\infty} t^{\beta-2}\,{\rm d}t\right)\\
 &\quad\leq C\|f\|_{\beta-2}r^{\beta} .
\end{align*}

\begin{lemma}\label{inverse}
The operator
\begin{equation*}
 \mathcal{A}:X_{\beta} \times \mathbb{R} \times \mathbb{R}^{n} \to Y_{\beta},\qquad
 \mathcal{A}(\psi,\sigma,d) = \psi-\mathcal{N}(V\psi)+\sigma+d \cdot y
\end{equation*}
is a bounded isomorphism.
\end{lemma}

\begin{proof}
Boundedness follows from \eqref{newtest} and $r^{2}V \leq c_{n}$.
We may subtract $f(0)$ from the datum since
$\mathcal{A}(0,f(0),0) = f(0)$.
Let $f \in X_{\beta}$. Set $u = \psi-f$ and extend $f$ by zero.
We want $u = O(r^{\beta})$ at zero and
\begin{equation}\label{uaux}
 -\Delta u-Vu = Vf\quad \text{in }\mathbb{R}^{n},\qquad
 u = \mathcal{N}\big(V(f+u)\big)-\sigma-d \cdot y.
\end{equation}
In degree $j$ the equation reads
\begin{equation*}
 -u_{j}''-\frac{n-1}{r}u_{j}'+\frac{j(j+m)}{r^{2}}u_{j} = V(r)(f_{j}+u_{j}).
\end{equation*}
For $j = 0,1$ and $0 < r < t_{0}$ one has, with $D = r\partial_{r}$,
\begin{equation*}
 -(D-\gamma_{+})(D-\gamma_{-})u_{j} = c_{n} f_{j},\qquad
 \gamma_{\pm } =
 \left\{\begin{array}{ll}
 \dfrac{-m \pm \sqrt{m(m-8)}}{2}, & j = 0,\\[6pt]
 \dfrac{-m \pm (m-2)}{2}, & j = 1 .
 \end{array}\right.
\end{equation*}
Here $\gamma_{-}\leq \gamma_{+} < 0$. Equality occurs for $n = 10$, $j = 0$,
with homogeneous solutions $r^{-4}$ and $r^{-4}\log r$.
For $\gamma = \gamma_{\pm } $ and $0 < r < t_{0}$, put
\begin{equation*}
 (D-\gamma)^{-1}h(r) = r^{\gamma}\int_{0}^{r}\frac{h(t)}{t^{1+\gamma}}\,{\rm d}t .
\end{equation*}
As $\gamma < 0 < \beta$,
\begin{equation*}
 \sup_{0 < r < t_{0}}r^{-\beta}|(D-\gamma)^{-1}h(r)|
 \leq \frac{1}{\beta-\gamma}\sup_{0 < t < t_{0}}t^{-\beta}|h(t)|.
\end{equation*}
Thus the condition $u_{j} = O(r^{\beta})$ at zero gives
\begin{align*}
 u_{j}&= -c_{n}(D-\gamma_{-})^{-1}(D-\gamma_{+})^{-1}f_{j},\\
 |u_{j}(r)|+r|u'_{j}(r)|&\leq Cr^{\beta}\|f\|_{\beta},\qquad 0 < r < t_{0} .
\end{align*}
Continue by the radial equation. Since $V = 0$ on $(t_{1},\infty)$,
\begin{equation*}
 \lim_{r \downarrow 0}r^{n-1}u'_{j}(r) = 0,\qquad
 u_{j} \in \operatorname{span}\{r^{j},r^{-j-m}\}\quad \text{for }r > t_{1} .
\end{equation*}
Consequently, for data of degrees zero and one,
\begin{equation*}
 \left\{\begin{aligned}
 \Delta\big(u-\mathcal{N}(V(f+u))\big)&= 0 &&\text{in }\mathbb{R}^{n},\\
 \big|u-\mathcal{N}(V(f+u))\big|&\leq C(1+|y|) &&\text{in }\mathbb{R}^{n} .
 \end{aligned}\right.
\end{equation*}
Liouville's theorem gives $u-\mathcal{N}(V(f+u)) = -\sigma-d \cdot y$.

Assume next that for every $r > 0$,
\begin{equation*}
 \int_{\mathbb{S}^{n-1}} f(r,\theta)\,{\rm d}S = 0,\qquad
 \int_{\mathbb{S}^{n-1}} f(r,\theta)\theta_{j}\,{\rm d}S = 0,
 \quad j = 1,\ldots,n .
\end{equation*}
On the same subspace of the completion of $C_{c}^{\infty}(\mathbb{R}^{n})$
in the Dirichlet norm the first spherical eigenvalue is $2n$.
In particular,
\begin{align*}
 \int_{\mathbb{R}^{n}}Vu^{2}\,{\rm d}y
 &\leq 2(n-2)\int_{0}^{\infty} r^{n-3}
       \int_{\mathbb{S}^{n-1}}u^{2}\,{\rm d}S\,{\rm d}r\\
 &\leq \frac{n-2}{n}\int_{\mathbb{R}^{n}}|\nabla u|^{2}\,{\rm d}y .
\end{align*}
As $Vf \in L^{2n/(n+2)}(\mathbb{R}^{n})$, the Lax--Milgram theorem gives
a weak solution of $-\Delta u-Vu = Vf$. All tests are allowed since
$V$ is radial.

Let $Y(r) = \|u(r,\cdot)\|_{L^{2}(\mathbb{S}^{n-1})}$. By density,
\begin{align*}
 Y^{2}(r)&\leq \left(\int_{r}^{\infty} t^{1-n}\,{\rm d}t\right)
 \int_{r}^{\infty} t^{n-1}\int_{\mathbb{S}^{n-1}}|u_{t}|^{2}\,{\rm d}S\,{\rm d}t
 \leq \frac{r^{-m}}m\|\nabla u\|_{2}^{2} .
\end{align*}
Where $Y > 0$, we have a.e. by interior $W^{2,p}$ estimates
\begin{align*}
 YY'&= \int_{\mathbb{S}^{n-1}}u u_{r}\,{\rm d}S,\\
 YY''&= \int_{\mathbb{S}^{n-1}}(u u_{rr}+u_{r}^{2})\,{\rm d}S-(Y')^{2}
       \geq \int_{\mathbb{S}^{n-1}}u u_{rr}\,{\rm d}S .
\end{align*}
Multiply the equation by $u/Y$ and integrate over $\mathbb{S}^{n-1}$.
Since $2n-r^{2}V \geq 4$,
\begin{equation*}
 -Y''-\frac{n-1}{r}Y'+\frac{4}{r^{2}}Y
 \leq V\|f(r,\cdot)\|_{2} \leq C\|f\|_{\beta} r^{\beta-2}.
\end{equation*}
For $\gamma = \beta,-m$,
\begin{equation*}
 \left(-\frac{\mathrm{d}^{2}}{\mathrm{d}r^{2}}
 -\frac{n-1}{r}\frac{\mathrm{d}}{\mathrm{d}r}+\frac{4}{r^{2}}\right) r^{\gamma}
 = \big(4-\gamma(\gamma+m)\big)r^{\gamma-2} > 0 .
\end{equation*}
For $\epsilon>0$ we have $Y=O(r^{-m/2})$ and hence
\begin{equation*}
 Y-\epsilon r^{-m}\longrightarrow
 \begin{cases}
 -\infty & (r\downarrow0),\\
 0 &(r\to\infty).
 \end{cases}
\end{equation*}
Comparison where $Y>0$ yields
\begin{equation*}
 Y(r)-\epsilon r^{-m}\leq C\|f\|_{\beta} r^{\beta} .
\end{equation*}
Let $\epsilon\downarrow0$. On annuli the interior estimate gives
\begin{align*}
 \sup_{r<|y|<2r}|u(y)|
 &\leq C\left(\frac{1}{r^{n/2}}
 \left(\int_{B_{4r}\setminus B_{r/2}} |u|^{2}\,{\rm d}y\right)^{1/2}
 + r^{2}\sup_{r/2<|y|<4r}|Vf|\right)\\
 &\leq C\left(\sup_{r/2<t<4r}Y(t)+r^{\beta}\|f\|_{\beta}\right)
 \leq Cr^{\beta}\|f\|_{\beta} .
\end{align*}
By \eqref{newtest}, $u-\mathcal{N}(V(f+u))$ is harmonic with a
removable singularity at zero. It has sublinear growth and mean
zero on spheres. By Liouville's theorem,
\begin{equation*}
 u=\mathcal{N}(V(f+u)),\qquad
 \mathcal{A}(f+u,0,0)=f .
\end{equation*}

If $f=0$, the growth at zero gives $u_{j}=0$ for $j=0,1$.
Extend the other modes by the Newtonian potential. Then
\begin{equation*}
 \left\{\begin{aligned}
 -Y''-\frac{n-1}{r}Y'+\frac{4}{r^{2}}Y&\leq0\quad\text{where }Y>0,\\
 \lim_{r\downarrow0}Y(r)&=\lim_{r\to\infty}Y(r)=0 .
 \end{aligned}\right.
\end{equation*}
Hence $Y=0$ and $\psi=0$, $\sigma=0$, $d=0$. The inverse is bounded by
the bounded inverse theorem.
\end{proof}

\subsection{The Dirichlet correction}

Take $\bar{f} \in C_{c}^{\infty}(\mathbb{R})$ equal to $f$ on $[-d_{0}/2,H+1]$.
For $a = (a_{2},\ldots,a_{k})$ and axial $z_{i}$, put
\begin{equation*}
 \begin{gathered}
  a_{1} = 0,\quad L = b\ell^{2},\quad s = La,\quad
 q_{i} = x_{i}(s)+\ell z_{i},\\
 |a| \leq 1,\quad |z_{i}| \leq 1,\quad i = 1,\ldots,k .
 \end{gathered}
\end{equation*}
For small $\ell$ the closed balls $\overline{B}_{\ell R}(q_{i})$ are
disjoint in $\Omega = \Omega_{s}$. We use $L_{s}$ as in Section~\ref{prepare}.

\begin{lemma}\label{global}
Let $D_{i}$ range over a bounded set in $X_{-2}$, with $D_{i} = 0$ on
$|y| \geq R/2$. Set
\begin{equation*}
 W(x) = \sum_{i = 1}^{k}(\mathcal{N} D_{i})((x-q_{i})/\ell).
\end{equation*}
For small $\ell$ there exists $U = h_{s}+L(W+w)$ satisfying
\begin{equation}\label{globalP}
 -\Delta U = \bar{f}(U)+b\sum_{i} D_{i}((x-q_{i})/\ell)\quad \text{in }\Omega,
 \qquad U = 0\quad \text{on }\partial\Omega.
\end{equation}
The correction $w$ is continuous in $(a,z_{1},\ldots,z_{k})$ and satisfies
\begin{equation*}
 \|w\|_{C^{1}(\overline{\Omega})}
 +\operatorname{Lip}_{(D_{1},\ldots,D_{k})}w \leq C\ell^{1/2}.
\end{equation*}
Here the Lipschitz constant is taken from $X_{-2}^{k}$ to
$C^{1}(\overline{\Omega})$ at fixed $a,z_{1},\ldots,z_{k}$.
\end{lemma}

\begin{proof}
Comparison with the Newtonian potential of $|y|^{-2}\mathbf{1}_{B_{R}}$ gives
\begin{equation*}
 |\mathcal{N} D_{i}(y)| \leq C_{R}\|D_{i}\|_{-2}
 \begin{cases}1+|\log |y||&0 < |y| \leq R,\\ |y|^{-m}&|y| > R .\end{cases}
\end{equation*}
For $|y| > R$, $|D^{j}\mathcal{N} D_{i}(y)| \leq C_{R}\|D_{i}\|_{-2}|y|^{-m-j}$
for $j = 1,2$. Take $p = 2n$. Then
\begin{equation}\label{potentialbounds}
 \begin{aligned}
 \|W\|_{L^{p}(\Omega)}
 &\leq \ell^{1/2}\sum_{i}\|\mathcal{N} D_{i}\|_{L^{p}(\mathbb{R}^{n})}
 \leq C\ell^{1/2}\sum_{i}\|D_{i}\|_{-2},\\
 \|W\|_{C^{2}(\partial\Omega)}&\leq C\ell^{m}\sum_{i}\|D_{i}\|_{-2}.
 \end{aligned}
\end{equation}
Since $-\Delta(LW) = b\sum_{i} D_{i}((x-q_{i})/\ell)$, the remaining equation is
\begin{equation*}
 L_{s} w = \frac{\bar{f}(h_{s}+L(W+w))-\bar{f}(h_{s})}{L}
                - f'(h_{s})w,\qquad w|_{\partial\Omega} = -W .
\end{equation*}
At zero the right hand side has $L^{p}$ norm at most
$\|\bar{f}'\|_{\infty}\|W\|_{p}$. Its derivative in $w$ satisfies, for
$\|w\|_{C^{1}} \leq 1$,
\begin{equation*}
 \|\bar{f}'(h_{s}+L(W+w))-f'(h_{s})\|_{p} \leq CL(1+\|W\|_{p}).
\end{equation*}
The Dirichlet estimate
\begin{equation*}
 \|w\|_{C^{1}(\overline{\Omega})} \leq C\|w\|_{W^{2,p}(\Omega)}
 \leq C\left(\|L_{s} w\|_{L^{p}(\Omega)}+\|W\|_{C^{2}(\partial\Omega)}\right)
\end{equation*}
gives a contraction on the unit ball of $C^{1}$. For two sets of densities at the same $a,z_{i}$, we have
\begin{align*}
 (1-CL)\|w-\widetilde{w}\|_{C^{1}(\overline\Omega)}
 &\leq C\left(\|W-\widetilde{W}\|_{L^{p}(\Omega)}
             +\|W-\widetilde{W}\|_{C^{2}(\partial\Omega)}\right)\\
 &\leq C\ell^{1/2}\sum_{i=1}^{k}\|D_{i}-\widetilde{D}_{i}\|_{-2}
\end{align*}
by \eqref{potentialbounds}. For continuity in the parameters, pull
back as in Section~\ref{prepare}. The coordinate changes are supported
away from the poles. There the potentials are smooth, and near the
poles translations are continuous in $L^{p}$.
\end{proof}

\subsection{The integral equations}

\begin{proof}[Proof of Proposition~\ref{sing}]
Take a smooth function $0 \leq \omega \leq 1$ which is one below $Z_{0} = v(t_{0})+1$ and
zero above $Z_{0}+1$. We use the same value $\tau = H_{1}(s)+L\sigma$ at all points
and put
\begin{equation}\label{single}
 F(t) = b(1+G(Z))+\omega(Z)(f(t)-b),\qquad Z = (t-\tau)/L.
\end{equation}
For bounded values of the parameters we have $\tau = H+O(L)$ and
\begin{equation*}
 F(t) =
 \begin{cases}
 f(t)+bG(Z)&Z \leq Z_{0},\\
 Ae^{t/L},\quad A = bc_{n} e^{-c_{*}-\tau/L}&Z \geq Z_{0}+1 .
 \end{cases}
\end{equation*}
On $[Z_{0},Z_{0}+1]$,
\begin{equation*}
 b(1+G(Z)) = bc_{n} e^{Z-c_{*}},\qquad
 \|\omega(Z)(f(\tau+LZ)-b)\|_{C^{2}([Z_{0},Z_{0}+1])} \leq CL.
\end{equation*}
In particular $F,F',F'' > 0$ on $[-d_{0}/2,\infty)$.

\smallskip
\noindent\textit{Choice of densities.}\enspace
In the $k$ balls we require
\begin{equation}\label{inner}
 U(q_{i}+\ell y) = \tau+L(v(|y|)+\psi_{i}(y)),\quad
 0 < |y| \leq R,\qquad \psi_{i} \in X_{\beta}.
\end{equation}
Writing $t_{i} = v+\psi_{i}$, let
\begin{equation}\label{density}
 D_{i} = G(t_{i})-(1-\omega(t_{i}))\big(\bar{f}(\tau+Lt_{i})/b-1\big).
\end{equation}
If $\omega(t_{i}) \ne 0$, then $v(R)-1 \leq t_{i} \leq Z_{0}+1$ for small
$\|\psi_{i}\|_{\beta}$. Thus $\bar{f}(\tau+Lt_{i}) = f(\tau+Lt_{i})$ there, and
\begin{equation*}
 \bar{f}(\tau+Lt_{i})+bD_{i}
 = b(1+G(t_{i}))+\omega(t_{i})(\bar{f}(\tau+Lt_{i})-b) = F(\tau+Lt_{i}).
\end{equation*}
By the choice \eqref{choiceR} we have $D_{i} = 0$ on $R/2 \leq |y| \leq R$. If
$\|\psi_{i}\|_{\beta},|\sigma| \leq \epsilon$ then
\begin{equation}\label{drest}
 \begin{aligned}
 D_{i}&= G(v)+V\psi_{i}+N_{i},\qquad \|D_{i}\|_{-2} \leq C,\\
 \|N_{i}\|_{\beta-2}&\leq C_{R}\epsilon^{2}+CL,\qquad
 \operatorname{Lip}_{\psi_{i},\sigma} N_{i} \leq C_{R}\epsilon+CL
       \quad \text{in }X_{\beta-2}.
 \end{aligned}
\end{equation}
For small $r = |y|$,
\begin{align*}
 |G(v+\psi_{i})-G(v)-V\psi_{i}|
   &= c_{n} r^{-2}|e^{\psi_{i}}-1-\psi_{i}| \leq C\epsilon^{2} r^{2\beta-2},\\
 |G'(v+\psi_{i})-V|&\leq C\epsilon r^{\beta-2}.
\end{align*}
On the remaining annulus $G''$ is bounded. For the last term of
\eqref{density} note that
\begin{equation*}
 |\bar{f}(\tau+Lt_{i})-b| \leq CL(1+|\log r|),\qquad
 \sup_{0 < r \leq R}r^{2-\beta}(1+|\log r|) < \infty .
\end{equation*}
Each derivative of $\bar{f}(\tau+Lt_{i})$ in $\sigma$ or $\psi_{i}$
has a factor $L$. Also $t_{i}$ is bounded on $\operatorname{supp}\omega'$.
In \eqref{drest} only the constants multiplying $L$ depend on the data.

\smallskip
\noindent\textit{The constant and linear terms.}\enspace
By \eqref{diff} and $a_{1} = 0$,
\begin{equation*}
 \tau-H_{i}(s) = L(\sigma+a_{i}),\quad
 \frac{h_{s}(q_{i}+\ell y)-H_{i}(s)}{L}
 = -\frac{1}{2}(y+z_{i})^{T}P_{i}(y+z_{i})+E_{i}(y).
\end{equation*}
Since $\nabla h_{s}(x_{i}(s)) = 0$ and $D^{2}h_{s}(x_{i}(s)) = -bP_{i}+O(|s|)$,
Taylor's formula gives
\begin{equation*}
 \|E_{i}\|_{C^{1}(\overline{B}_{R})} \leq C_{R}(\ell+|s|) = O(\ell).
\end{equation*}
Put
\begin{equation*}
 B_{i}(y) = E_{i}(y)+w(q_{i}+\ell y)
          +\sum_{j \ne i}(\mathcal{N} D_{j})((q_{i}-q_{j})/\ell+y).
\end{equation*}
Since $\min_{i \ne j}|q_{i}-q_{j}| \geq c > 0$, for $j \ne i$ we have
\begin{align*}
 \|(\mathcal{N} D_{j})((q_{i}-q_{j})/\ell+\cdot)\|_{C^{1}(\overline{B}_{R})}
 &\leq C\ell^{m}\|D_{j}\|_{-2},\\
 \|B_{i}\|_{Y_{\beta}}+\operatorname{Lip}_{\psi_{1},\ldots,\psi_{k},\sigma}B_{i}
 &\leq C\ell^{1/2}
\end{align*}
by Lemma~\ref{global}, \eqref{drest} and $C^{1}(\overline{B}_{R}) \subset Y_{\beta}$.

From $U = h_{s}+L(W+w)$,
\begin{equation*}
 \frac{U(q_{i}+\ell y)-\tau}{L}
 = -\sigma-a_{i}-\frac{1}{2}(y+z_{i})^{T}P_{i}(y+z_{i})+\mathcal{N}(D_{i})+B_{i} .
\end{equation*}
Subtracting $v = -|y|^{2}/(2n)+\mathcal{N}(G(v))$ and using \eqref{drest}, we see
that \eqref{inner} amounts to
\begin{equation}\label{volume}
 \begin{aligned}
 \mathcal{A}(\psi_{i},\sigma+a_{i},P_{i} z_{i})
 = {}&-\frac{1}{2} y^{T}(P_{i}-I/n)y-\frac{1}{2} z_{i}^{T}P_{i} z_{i}\\
      &+\mathcal{N}(N_{i})+B_{i},\qquad i = 1,\ldots,k .
 \end{aligned}
\end{equation}
Put $\delta = \max_{i}\|P_{i}-I/n\| \leq 1/(2n)$. By Lemma~\ref{inverse}, the constant and linear terms $c_{i},d_{i}$
on the left of \eqref{volume} determine all the parameters,
\begin{equation*}
 \left\{\begin{aligned}
  \sigma+a_{i}&= c_{i},\quad a_{1} = 0,\\
  P_{i} z_{i}&= d_{i}
 \end{aligned}\right.
 \quad \Longleftrightarrow\quad
 \left\{\begin{aligned}
  \sigma&= c_{1},\qquad a_{i} = c_{i}-c_{1},\\
  z_{i}&= P_{i}^{-1}d_{i},\qquad \|P_{i}^{-1}\| \leq 2n .
 \end{aligned}\right.
\end{equation*}
We work with even functions of each transverse variable.
By uniqueness in Lemmas~\ref{inverse} and \ref{global} these symmetries
are preserved, so $d_{i}$ and $z_{i}$ are axial.

\smallskip
\noindent\textit{Choice of the parameters.}\enspace
With the maximum norm on each product write
\begin{equation*}
 X=(\psi_{1},\ldots,\psi_{k},\sigma),\qquad p=(a,z_{1},\ldots,z_{k}).
\end{equation*}
The equations after inversion read
\begin{equation*}
 X=\mathcal{T}_{X}(X,p),\qquad p=\mathcal{T}_{p}(X,p),\qquad
 \mathcal{T}=(\mathcal{T}_{X},\mathcal{T}_{p}).
\end{equation*}
By Lemma~\ref{inverse}, \eqref{newtest}, \eqref{drest} and the
estimate for $B_{i}$, on $\|X\|,|p|\leq\epsilon$,
\begin{align*}
 \|\mathcal{T}(X,p)\|
 &\leq C\left(\delta+|p|^{2}+
 \max_{1\leq i\leq k}\big(\|N_{i}\|_{\beta-2}+\|B_{i}\|_{Y_{\beta}}\big)\right)\\
 &\leq C(\delta+\epsilon^{2})+o(1),\\
 \operatorname{Lip}_{X}\mathcal{T}(\cdot,p)&\leq C\epsilon+o(1).
\end{align*}
Here $C$ depends only on $n,k$ and the radial solution.
The remainders tend to zero with $\ell$ for fixed data.
First take $\epsilon$ small, also for the last two steps below.
Then choose $\delta_{n,k}$ and finally $\ell$ so that
\begin{equation*}
 \begin{gathered}
  C\epsilon<\frac{1}{4},\qquad C\delta_{n,k}<\frac{\epsilon}{4},\\
 \sup_{\|X\|,|p|\leq\epsilon}\|\mathcal{T}(X,p)\|\leq\epsilon,\qquad
 \sup_{|p|\leq\epsilon}\operatorname{Lip}_{X}\mathcal{T}(\cdot,p)\leq\frac{1}{2} .
 \end{gathered}
\end{equation*}
Thus $X=\mathcal{T}_{X}(X,p)$ has a unique solution $X(p)$ in the ball.
For fixed $X$, \eqref{density} and Lemma~\ref{global} give continuity
in $p$ of $D_{i}$ in $X_{-2}$ and of $B_{i}$ in $Y_{\beta}$. Hence
\begin{align*}
 \|X(p')-X(p)\|
 &\leq \frac{1}{2}\|X(p')-X(p)\|\\
 &\quad+\|\mathcal{T}_{X}(X(p),p')-\mathcal{T}_{X}(X(p),p)\| .
\end{align*}
It follows that $X(p')\to X(p)$ as $p'\to p$.
Brouwer's theorem applied to $p\mapsto\mathcal{T}_{p}(X(p),p)$ in
$|p|\leq\epsilon$ gives a solution of \eqref{volume}.

\smallskip
\noindent\textit{The equation off the $k$ balls.}\enspace
On $|y| \geq R$ we obtain by harmonicity and the estimates \eqref{newtest} and
\eqref{drest} that
\begin{equation*}
 |\mathcal{N} D_{i}(y)| \leq |d_{*}|R^{-m}
    +\|\mathcal{N}(V\psi_{i}+N_{i})\|_{L^{\infty}(\partial B_{R})}
 \leq 1/4+C_{R}\epsilon+o(1) .
\end{equation*}
At most one center can be within a fixed small distance of $x$.
The other terms are $O(\ell^{m})$. Hence for $\epsilon$ small, $|W+w| \leq 1$ on
$\Omega \setminus \bigcup_{i} B_{\ell R}(q_{i})$. In a fixed neighborhood of $x_{i}$
we have $-D^{2}h_{s} \geq bI/(2n)$ provided $\delta_{n,k} < 1/(4n)$ and $|s|$ is
sufficiently small. Consequently
\begin{align*}
 h_{s}(x)&\leq H_{i}(s)-b|x-x_{i}(s)|^{2}/(4n),\\
 \frac{U(q_{i}+\ell y)-\tau}{L}
 &\leq -\frac{|y+z_{i}|^{2}}{4n}+1+2\epsilon
 \leq -\frac{|y|^{2}}{16n}+1+2\epsilon < s_{c}\quad (|y| \geq R).
\end{align*}
In the remaining part of the domain $h_{s} \leq H-c$, whence
$(U-\tau)/L \to -\infty$ uniformly. It follows that outside the $k$ balls
\begin{equation*}
 -d_{0}/2 < -L \leq U \leq \tau+Ls_{c} < H+1,\qquad F(U) = f(U) = \bar{f}(U).
\end{equation*}
Combining this with \eqref{globalP} and \eqref{density} we obtain the equation
in the sense of distributions in $\Omega$.

The integrals at the poles are finite. Indeed,
\begin{align*}
 \int_{B_{R}}|D_{i}(y)|^{2}\,{\rm d}y
 &\leq C\int_{0}^{R} r^{n-5}\,{\rm d}r <\infty,\\
 \int_{\mathbb{R}^{n}}|\nabla\mathcal{N}D_{i}|^{2}\,{\rm d}y
 &\leq C\|D_{i}\|_{L^{2n/(n+2)}(B_{R})}^{2} .
\end{align*}
Thus $U\in H^{1}_{0}(\Omega)$ and $F(U)\in L^{2}(\Omega)$.
By \eqref{inner} and the bound outside the balls,
\begin{equation*}
 U>-\frac{d_{0}}{2},\qquad -\Delta U=F(U)\geq F(-d_{0}/2)>0 .
\end{equation*}
Hence $U>0$ in $\Omega$. It is smooth off the $q_{i}$.
For $x = q_{i}+\ell y$ near $q_{i}$, \eqref{inner} gives
\begin{align*}
 U(x)+2L\log|x-q_{i}|
 &= \tau+L(c_{*}+2\log\ell)+L\psi_{i}(y)\\
 &= L\log\frac{c_{n} L}{A}+O(|x-q_{i}|^{\beta}).
\end{align*}

\smallskip
\noindent\textit{Stability.}\enspace
By \eqref{reg} choose $\mu > 0$ and $\alpha$ such that
\begin{equation*}
 \begin{gathered}
  \lambda_{1}\big(-\Delta - \alpha f'(h)\big) > 2\mu,\qquad
 2\alpha(n-2) \leq \frac{(n-2)^{2}}{4},\\
 \left\{\begin{array}{ll}
 \alpha = 1 &\text{if }n = 10,\\
 1 < \alpha \leq 2 &\text{if }n > 10 .
 \end{array}\right.
 \end{gathered}
\end{equation*}
We seek a positive supersolution of $\mathcal{L} = -\Delta - \alpha F'(U)-\mu$
away from $q_{1},\ldots,q_{k}$. In $0 < r = |x-q_{i}|/\ell \leq R$, put
$Z = (U-\tau)/L$. By \eqref{single},
\begin{align*}
 F'(U)&= \frac{1}{\ell^{2}}G'(Z)+\omega(Z)f'(U)
                  +\frac{\omega'(Z)}{L}\big(f(U)-b\big),\\
 \ell^{2}\big(\alpha F'(U)+\mu\big)
 &\leq \frac{m^{2}}{4r^{2}}+C_{R}\epsilon r^{\beta-2}+M\ell^{2} .
\end{align*}
Indeed $r^{2}G'(v+\psi_{i}) = c_{n}e^{\psi_{i}}$ near zero and
$G'(v+\psi_{i}) = G'(v)+O_{R}(\epsilon)$ on the remaining annulus.
Where $\omega \ne 0$ the values of $U$ are bounded. On the support
of $\omega'$ we have $f(U)-b = O(L)$.
Put
\begin{equation*}
 Y_{i}(r) = r^{-m/2}(1-A_{0}\epsilon r^{\beta}-M\ell^{2} r^{2}),
 \qquad A_{0}\beta^{2} \geq C_{R} .
\end{equation*}
The identity
\begin{equation*}
 \left(-\Delta_{y}-\frac{m^{2}}{4r^{2}}\right)(-r^{-m/2+\gamma})
 = \gamma^{2} r^{-m/2+\gamma-2}
\end{equation*}
gives, for small $\epsilon$ and then small $\ell$,
\begin{equation*}
 \begin{gathered}
  0 < Y_{i} \leq r^{-m/2},\\
 \ell^{2}\mathcal{L}[Y_{i}(|x-q_{i}|/\ell)]
 \geq r^{-m/2}\big((A_{0}\beta^{2}-C_{R})\epsilon r^{\beta-2}
                       +3M\ell^{2}\big) \geq 0 .
 \end{gathered}
\end{equation*}
We may take $1 \leq \alpha \leq 2$. Thus only $M$ in this estimate
depends on the given family.

For $R/2 \leq r \leq R$, $v$ is bounded and $v+\psi_{i} < s_{c}$ by
\eqref{choiceR}. Thus, by \eqref{inner} and the exterior estimate,
\begin{equation*}
 U = h_{s}+O(L),\qquad F'(U) = f'(U)
 \quad \text{if }\ \min_{1 \leq i \leq k}|x-q_{i}| \geq \frac{\ell R}{2} .
\end{equation*}
Set $T_{s} = -\Delta - \alpha f'(h_{s})-2\mu$. In the same region,
\begin{equation*}
 \mathcal{L}-T_{s} = \mu+\alpha\big(f'(h_{s})-f'(U)\big) \geq \frac{\mu}{2}.
\end{equation*}
Since $\lambda_{1}(T_{s}) > 0$, the solution of
\begin{equation*}
 T_{s}\Phi_{s} = 1\quad \text{in }\Omega_{s},\qquad
 \Phi_{s} = 0\quad \text{on }\partial\Omega_{s}
\end{equation*}
satisfies $0 < \Phi_{s} \leq C$. For $t_{i} = |x-q_{i}|$, $p = m-1$, we have
\begin{equation*}
 T_{s}(t_{i}^{-p}) = \frac{1}{t_{i}^{p}}
 \left(\frac{p}{t_{i}^{2}}-\alpha f'(h_{s})-2\mu\right).
\end{equation*}
The right hand side is positive near $q_{i}$ and bounded from below
elsewhere. Hence for $C$ sufficiently large,
\begin{equation*}
 Y_{o} = a_{0}\ell^{p}\left(\sum_{i = 1}^{k} \frac{1}{|x-q_{i}|^{p}}+C\Phi_{s}\right),
 \qquad \mathcal{L} Y_{o} \geq T_{s}Y_{o} \geq 0 .
\end{equation*}
Choose $a_{0}$ so that $(R/2)^{p-m/2} < a_{0} < R^{p-m/2}$, which is possible
since $p > m/2$. For $R/2 \leq r \leq R$,
\begin{align*}
 r^{m/2}Y_{o}(q_{i}+\ell y)&= a_{0}r^{m/2-p}+O(\ell^{p}),\\
 r^{m/2}Y_{i}(r)&= 1-A_{0}\epsilon r^{\beta}-M\ell^{2}r^{2} .
\end{align*}
For small $\epsilon,\ell$, $Y_{i} < Y_{o}$ at $r = R/2$ and $Y_{i} > Y_{o}$ at $r = R$.
Define
\begin{equation*}
 Y(x) = \left\{\begin{array}{ll}
 Y_{i}(r),&0 < |x-q_{i}| < \ell R/2,\\
 \min\{Y_{i}(r),Y_{o}(x)\},&\ell R/2 \leq |x-q_{i}| \leq \ell R,\\
 Y_{o}(x),&x \in \Omega \setminus \displaystyle\bigcup_{i = 1}^{k}\overline{B}_{\ell R}(q_{i}).
 \end{array}\right.
\end{equation*}
On each annulus, apply $-\Delta|u| \leq -\operatorname{sgn}(u)\Delta u$
to $u = Y_{i}-Y_{o}$, using $\sqrt{u^{2}+\delta^{2}}$ and letting $\delta \downarrow 0$.
This gives
\begin{equation*}
 \mathcal{L}\min\{Y_{i},Y_{o}\} = \frac{1}{2}\mathcal{L}(Y_{i}+Y_{o}-|Y_{i}-Y_{o}|) \geq 0 .
\end{equation*}
Hence, for $\xi \in C_{c}^{\infty}(\Omega \setminus \{q_{1},\ldots,q_{k}\})$,
\begin{align*}
 \int_{\Omega}\big(\alpha F'(U)+\mu\big)\xi^{2}\,{\rm d}x
 &\leq \int_{\Omega}\nabla Y \cdot \nabla\left(\frac{\xi^{2}}{Y}\right)\,{\rm d}x\\
 &= \int_{\Omega}|\nabla\xi|^{2}\,{\rm d}x-
   \int_{\Omega}\left|\nabla\xi-\frac{\xi}{Y}\nabla Y\right|^{2}\,{\rm d}x
 \leq \int_{\Omega}|\nabla\xi|^{2}\,{\rm d}x .
\end{align*}
For a fixed smooth test, cutting out balls of radius $t$ costs
$O(t^{n-2})$ in Dirichlet energy. Use density and Fatou's lemma
to reach $H^{1}_{0}(\Omega)$. For $\alpha > 1$ we have
\begin{equation*}
 \int_{\Omega} (|\nabla \xi|^{2}-F'(U)\xi^{2})
 \geq (1-\alpha^{-1})\int_{\Omega}|\nabla \xi|^{2}+
           \mu \alpha^{-1}\int_{\Omega}\xi^{2} .
\end{equation*}
This proves the proposition.
\end{proof}

\section{Proof of Theorem \ref{main}}\label{endsec}

\begin{proof}
Apply Proposition~\ref{round} to the solution of Theorem~\ref{regular}
with $\delta < \delta_{n,k}$. Keep the maxima in disjoint neighborhoods.
For small $\ell$, Proposition~\ref{sing} gives
\begin{equation*}
 \begin{gathered}
  U \in H^{1}_{0}(\Omega_{s}) \setminus L^{\infty}(\Omega_{s}),\quad
 -\Delta U = F(U) \in L^{2}(\Omega_{s}),\\
 \int_{\Omega_{s}} F'(U)\xi^{2}\,{\rm d}x \leq \int_{\Omega_{s}}|\nabla \xi|^{2}\,{\rm d}x
 \quad (\xi \in C_{c}^{1}(\Omega_{s})).
 \end{gathered}
\end{equation*}
Thus the Brezis--V\'azquez criterion \cite[Theorem~3.1]{BV}
gives $\lambda^* = 1$ and $u^* = U$ a.e. Write $\Omega = \Omega_{s}$.

Put $\rho^{2}=A/L$, $\rho>0$. Under the change of variables
\begin{equation*}
 y=\rho x,\qquad \widetilde{\Omega}=\rho\Omega,\qquad
 \widetilde{U}(y)=\frac{1}{L}U(x),\qquad
 \widetilde{F}(t)=\frac{1}{A}F(Lt),
\end{equation*}
the equation and the expansion become
\begin{align*}
 -\Delta_{y}\widetilde{U}
 &=\frac{1}{L\rho^{2}}F(U)=\widetilde{F}(\widetilde{U}),\qquad
 \widetilde{F}(t)=e^{t}\quad(t\text{ large}),\\
 \widetilde{U}(y)+2\log|y-\rho q_{i}|
 &=\log\frac{c_{n} L}{A}+2\log\rho+O(|y-\rho q_{i}|^{\beta})\\
 &=\log c_{n}+O(|y-\rho q_{i}|^{\beta}).
\end{align*}
The order of solutions and $\lambda$ are unchanged.
Since $\rho^{2}\widetilde{F}'(\widetilde{U}(y))=F'(U(x))$,
\begin{align*}
 &\int_{\widetilde{\Omega}}\big(|\nabla_{y}\xi(y/\rho)|^{2}
       -\widetilde{F}'(\widetilde{U}(y))\xi(y/\rho)^{2}\big)\,{\rm d}y\\
 &\qquad=\rho^{n-2}\int_{\Omega}\big(|\nabla\xi|^{2}-F'(U)\xi^{2}\big)\,{\rm d}x
 \geq\frac{\mu}{\rho^{2}}\int_{\widetilde{\Omega}}\xi(y/\rho)^{2}\,{\rm d}y.
\end{align*}
For $n>10$ the bound in terms of the Dirichlet integral is unchanged.
Dropping tildes, we apply the mean value inequality to the superharmonic
minimal solutions. Monotone convergence then yields
\begin{align*}
 \liminf_{\lambda \uparrow 1}u_{\lambda}(q_{i})
 &\geq \frac{1}{|B_{r}|}\int_{B_{r}(q_{i})}u^*\\
 &= -2\log r+\log c_{n}+2/n+O(r^{\beta}) \longrightarrow \infty
 \qquad (r \downarrow 0).
\end{align*}
Away from $\{q_{1},\ldots,q_{k}\}$, the bound $u_{\lambda} \leq u^*$ gives smooth local
convergence by interior and boundary elliptic estimates.
\end{proof}
As in Section~\ref{peaks}, we can approximate any $k$ distinct
collinear points up to similarity. Indeed, the displacements
in Proposition~\ref{round} are arbitrarily small and
$q_{i} \to x_{i}$ in Proposition~\ref{sing}.

\section*{Declaration of AI usage}
The authors used ChatGPT and Codex to explore and check the proofs,
draft and revise the text, and prepare the \LaTeX{} source.

\end{document}